\documentclass[12pt]{article}
\usepackage[margin=1in, a4paper]{geometry}

\usepackage{enumerate,color,graphicx}
\usepackage{amsmath,amsfonts,amssymb,amsthm}

\usepackage{hyperref}
\usepackage{todonotes}
\usepackage[normalem]{ulem}

\numberwithin{equation}{section}

\def\ZZ{{\mathbb Z}}
\def\RR{{\mathbb R}}

\def\SSphere{{\mathbb S}}

\newcounter{marnote}

\newtheorem{theorem}{Theorem}[section]
\newtheorem{proposition}[theorem]{Proposition}
\newtheorem{corollary}[theorem]{Corollary}
\newtheorem{lemma}[theorem]{Lemma}

\newtheorem{remark}[theorem]{Remark}

\def\deg{{\rm deg}\,}
\def\vareps{\varepsilon}

\def\tr{\mathrm{tr}}

\DeclareFontFamily{OT1}{rsfs}{}
\DeclareFontShape{OT1}{rsfs}{m}{n}{ <-7> rsfs5 <7-10> rsfs7 <10-> rsfs10}{}
\DeclareMathAlphabet{\mycal}{OT1}{rsfs}{m}{n}

\begin{document}
\title{Compactness of the solution set of the fully nonlinear Yamabe problem under a non-vanishing Weyl curvature condition in dimensions $n \geq 6$}
\author{YanYan Li\thanks{Department of Mathematics,
Rutgers University,
110 Frelinghuysen Road,
Piscataway, NJ 08854,
USA.~Email address: yyli@math.rutgers.edu}~ and Luc Nguyen\thanks{Mathematical Institute and St Edmund Hall, 
University of Oxford, 
Andrew Wiles Building, 
Radcliffe Observatory Quarter, 
Woodstock Road,
Oxford OX2 6GG, UK.~Email: luc.nguyen@maths.ox.ac.uk}}

\date{}

\maketitle

\begin{abstract}
Let $(M,g)$ be an $n$-dimensional closed Riemannian manifold. We prove that the solution set of the fully nonlinear Yamabe equation on $(M,g)$ is compact in $C^4(M,g)$ 
under the assumption that $|\mathrm{Weyl}_g| > 0$ on $M$ and $n \geq 6$, or $|\mathrm{Weyl}_g| + |\nabla \mathrm{Weyl}_g|  > 0$ on $M$ and $n \geq 8$.



\end{abstract}

\setcounter{tocdepth}{1}
\tableofcontents

%----------------------------------------------------------------------------%
\section{Introduction}

Let $(M^n,g)$ be a smooth $n$-dimensional closed Riemannian manifold. For a function $f$ defined on a cone $\Gamma \subset \RR^n$ to be specified momentarily, we consider the fully nonlinear Yamabe problem
\begin{equation}
f(\lambda(A_{w^{-2}g })) = 1, \quad \lambda(A_{w^{-2}g }) \in \Gamma, \quad   \text{ and }  w > 0 \quad \text{ on } M,
	\label{Eq:FNLY}
\end{equation}
where $w > 0$ is the unknown, $A_{w^{-2}g }$ is the $(0,2)$ Schouten tensor of the metric $w^{-2}g$ and $\lambda(A_{w^{-2}g})$ is the vector of eigenvalues of $A_{w^{-2}g }$ with respect to $w^{-2}g$. Recall that $A_{w^{-2}g}$ is related to $A_g$ via
\begin{equation}
A_{w^{-2} g} = w^{-1} \nabla_g^2 w - \frac{1}{2w^2} |dw|_g^2 g + A_g,
	\label{Eq:SchTra}
\end{equation}

The fully nonlinear Yamabe problem \eqref{Eq:FNLY} is a fully nonlinear generalization of the celebrated Yamabe problem (hereafter referred to as the $\sigma_1$-Yamabe problem) on the existence of a metric of constant scalar curvature in a given conformal class of metrics on a closed manifold. The existence of a solution to the $\sigma_1$-Yamabe problem was resolved by the combined works of Yamabe \cite{Yamabe60}, Trudinger \cite{Trudinger68}, Aubin \cite{Aubin76} and Schoen \cite{Schoen84}. The compactness of the solution set of the Yamabe problem is true in dimensions $n \leq 24$ (Li and Zhu \cite{LiZhu99} for $n = 3$; Druet \cite{Druet03}, Li and Zhang \cite{LiZhang04} for $n = 4$; Druet \cite{Druet04} for $n = 5$, Li and Zhang \cite{LiZhang05} for $n \leq 9$, Marques \cite{Marques05} for $n \le 7$; Li and Zhang \cite{LiZhang07} for $n \leq 11$; Khuri, Marques and Schoen \cite{KMS09} for $n \leq 24$) and false in dimensions $n \geq 25$ (Brendle \cite{Brendle08} for $n \geq 52$; Brendle and Marques \cite{BrendleM09} for $25 \leq n\leq 51$).

The pair $(f,\Gamma)$ is assumed to satisfy the following conditions:
\begin{align}
&\Gamma \subset \RR^n \text{ is an open convex symmetric cone with vertex at the origin},\label{ConvexCone}\\
&\Gamma_n := \{\lambda \in \RR^n| \lambda_i > 0\} \subset \Gamma \subset \Gamma_1 := \{\lambda \in \RR^n| \lambda_1 + \ldots + \lambda_n > 0\}.\label{PositiveCone}\\
&f \in C^\infty(\Gamma) \cap C^0(\bar\Gamma) \text{  is
a non-negative symmetric function of $\lambda$},\label{f-smoothness}\\
&f > 0, \quad \frac{\partial f}{\partial \lambda_j} > 0 \text{ in } \Gamma \,
(1 \leq j \leq n), \quad \text{ and } f|_{\partial\Gamma} =
0,\label{f-ellipticity}\\
&f \text{ is homogeneous of degree one on } \Gamma,\label{f-homogeneity}\\
&f \text{ is concave in } \Gamma. \label{f-concavity}
\end{align}
Important examples of such $(f,\Gamma)$ are
$(\sigma_k^{1/k},\Gamma_k)$ where $\sigma_k$ is the $k$-th
elementary symmetric function, i.e. $\sigma_k(\lambda)$ $=$
$\sum_{i_1 < \ldots < i_k} \lambda_{i_1} \ldots \lambda_{i_k}$, and
$\Gamma_k$ $=$ $\{\lambda \in \RR^n: \sigma_l(\lambda) > 0, 1 \leq l
\leq k\}$. Fully nonlinear elliptic Hessian equations involving $(f,\Gamma)$ were first studied in Caffarelli, Nirenberg and Spruck \cite{C-N-S-Acta}. When $(f,\Gamma) = (\sigma_k^{1/k},\Gamma_k)$, \eqref{Eq:FNLY} was first introduced by Viaclovsky \cite{Viac00-Duke}.

Assuming the existence of a conformal metric whose eigenvalues of the Schouten tensor belong to $\Gamma$ and aside from the $\sigma_1$-Yamabe case, the existence of a solution of the fully nonlinear Yamabe equation \eqref{Eq:FNLY} has been proved in the following cases:
\begin{itemize}
\item $(f,\Gamma) = (\sigma_2^{1/2}, \Gamma_2)$ and $n \geq 3$: see Chang, Gursky and Yang \cite{CGY02-AnnM} for $n = 4$, Ge and Wang \cite{GeWang06} for $n \geq 9$, Sheng, Trudinger and Wang \cite{STW07} for $n \geq 3$. 
\item $g$ is locally conformally flat: see Guan and Wang \cite{GW03-IMRN}, Li and Li \cite{LiLi03, LiLi05}. 
\item The number $\mu_\Gamma \in [0,n-1]$ defined by $(-\mu_\Gamma, 1, \ldots, 1) \in \partial\Gamma$ satisfies $\mu_\Gamma \leq 1$: see  Gursky and Viaclovsky  \cite{GV04} for $\mu_\Gamma < 1$; Li and Nguyen \cite{LiNgPoorMan} for $\mu_\Gamma \leq 1$. This includes the case $(f,\Gamma) = (\sigma_k^{1/k},\Gamma_k)$ for $k \geq n/2$.
\end{itemize}
The works \cite{CGY02-AnnM, GW03-IMRN, GV04, LiLi03, LiLi05, LiNgPoorMan} also established compactness of the solution set in the respective settings considered therein, provided $(M^n,g)$ is not conformally equivalent to the standard sphere. Moreover, when $(f,\Gamma) = (\sigma_2^{1/2}, \Gamma_2)$ and $n = 4$, the solution is actually unique, see Gursky and Streets \cite{GurskyStreets18-GT}. On the other hand, when $(f,\Gamma) = (\sigma_2^{1/2}, \Gamma_2)$ and $n \geq 27$,  Deng, Lu and Wei \cite{DengLuWei26-Arxiv} constructed a metric $g$ on the sphere $\mathbb{S}^n$ for which the solution set is non-compact. However, when $(f,\Gamma) \neq (\sigma_1,\Gamma_1)$, $g$ is not locally conformally flat and $\mu_\Gamma > 1$, apart from the non-compactness examples in \cite{DengLuWei26-Arxiv}, the aforementioned compactness results do not apply and it has been an open problem whether the solution set of the fully nonlinear Yamabe equation \eqref{Eq:FNLY} is compact. While completing the present work, we were informed that compactness for $(f,\Gamma) = (\sigma_2^{1/2},\Gamma_2)$ has been achieved for $5 \leq n \leq 26$ (Deng, Lu, Wei and Ye \cite{DengLuWeiYe-PC}).

The main result of the paper is the following compactness result.

\begin{theorem}\label{Thm1}
Let $(M,g)$ be a smooth closed Riemannian manifold of dimension $n \geq 6$, and let $(f,\Gamma)$ satisfy \eqref{ConvexCone}-\eqref{f-concavity}. Suppose that one of the following conditions holds:
\begin{enumerate}[(i)]
\item $n \geq 6$ and $|\mathrm{Weyl}_g| > 0$ on $M$.
\item $n \geq 8$ and $|\mathrm{Weyl}_g| + |\nabla\mathrm{Weyl}_g| > 0$ on $M$.
\end{enumerate}
Then there exists a constant $C$ depending on $n$, $(f,\Gamma)$ and $(M,g)$ such that any solution $w$ to the fully nonlinear Yamabe equation \eqref{Eq:FNLY} satisfies $\|\ln w\|_{C^4(M,g)} \leq C$.
\end{theorem}

For the $\sigma_1$-Yamabe problem, the compactness of the solution set was proved independently by Li and Zhang \cite{LiZhang05} and Marques \cite{Marques05} under the assumption $|\mathrm{Weyl}_g| > 0$ for $n \geq 6$. Moreover, Li and Zhang \cite{LiZhang05} proved compactness under the weaker condition $|\mathrm{Weyl}_g| + |\nabla \mathrm{Weyl}_g| > 0$ for $n \geq 8$. On the other hand, Marques \cite{Marques09-CVPDE} constructed examples exhibiting blow-up in dimensions $n \geq 52$ for which the first non-zero covariant derivative of $\mathrm{Weyl}_g$ at the blow-up point is of order three. Very recently, Gong, Li and Matos \cite{GongLiMatos26} obtained further blow-up examples in the same dimensions for which $\mathrm{Weyl}_g$ vanishes to order two at the blow-up point. This order of vanishing of the Weyl tensor is sharp, in view of the compactness result in \cite{LiZhang05}.

We note that the condition $|\mathrm{Weyl}_g| > 0$ is generic among Riemannian metrics in dimensions $n \geq 4$.  For an $n$-dimensional embedded hypersurface in $\RR^{n+1}$, this condition is equivalent to the absence of quasi-umbilic points. In particular, ellipsoids in $\RR^{n+1}$ with pairwise distinct axis lengths have this property. See Appendix \ref{App:Ellipsoids}.

A consequence of Theorem \ref{Thm1} and a by-now-standard degree argument (see, e.g., \cite[p. 132]{LiLi05}) is the following existence result:

\begin{theorem}\label{ThmE}
Assume in addition to the assumptions of Theorem \ref{Thm1} that $\lambda(A_g) \in \Gamma$ in $M$. Then the fully nonlinear Yamabe equation \eqref{Eq:FNLY} has a smooth solution $w$.
\end{theorem}

In fact, our treatment gives a slightly stronger result: Under the assumptions of Theorem \ref{ThmE}, there exist a neighborhood $\mathcal{U}$ of $g$ in the $C^{11}$-topology and a constant $C > 1$ such that the fully nonlinear Yamabe equation \eqref{Eq:FNLY} on $(M,\tilde g)$ with $\tilde g \in \mathcal{U}$ has a solution and all its solutions $w$ satisfy $\|\ln w\|_{C^{4}(M,g)} \leq C$.

Theorem \ref{Thm1} is obtained as a consequence of a local blow-up analysis. More precisely, let $\{g_i\}$ be a sequence of Riemannian metrics on the closed unit ball $\bar B = \bar B_{1}(0) \subset \RR^n$ which converges smoothly to some smooth metric $g_\infty$ on $\bar B$. Let $\{w_i\} \subset C^\infty(\bar B)$ satisfy 
\begin{equation}
f(\lambda(A_{w_i^{-2}g_i})) = 1, \quad \lambda(A_{w_i^{-2}g_i}) \in \Gamma, \quad \text{ and } w_i > 0  \text{ in } B,
	\label{Eq:s2Yi}
\end{equation}
and suppose for some $C_0$ that
\begin{equation}
\frac{1}{\lambda_i} := w_i(0)  \rightarrow 0, \nabla w_i(0) = 0 \text{ and } \inf_B w_i \geq \frac{1}{C_0 \lambda_i}.
	\label{Eq:wiBl}
\end{equation}
In view of available first and second derivative estimates (see \cite{Chen05, GW03-IMRN, J-L-L, LiLi03, Li09-CPAM, Wang06}) and elliptic estimates, Theorem \ref{Thm1} follows immediately from the following statement:

\begin{theorem}\label{Thm:Comp}
Let $n \geq 6$ and $\{g_i\}$ be a sequence of Riemannian metrics on the closed unit ball $\bar B \subset \RR^n$ which converges smoothly to some smooth metric $g_\infty$ on $\bar B$. Let $\{w_i\} \subset C^\infty(\bar B)$ be a sequence of solutions of \eqref{Eq:s2Yi} satisfying \eqref{Eq:wiBl}. Then the following assertions hold.
\begin{enumerate}[(i)]
\item If $n = 6$, then $|\mathrm{Weyl}_{g_i}(0)| \rightarrow 0$.

\item If $n = 7$, then $|\mathrm{Weyl}_{g_i}(0)|\lambda_i^\nu$ is bounded for any $0 < \nu < \frac{1}{2}$.

\item If $n = 8$, then $|\mathrm{Weyl}_{g_i}(0)|\lambda_i$ is bounded and $|\nabla \mathrm{Weyl}_{g_i}(0)| \rightarrow 0$.

\item If $n = 9, 10$, then $|\mathrm{Weyl}_{g_i}(0)|\lambda_i^{1+\nu} + |\nabla \mathrm{Weyl}_{g_i}(0)| \lambda_i^\nu$ is bounded for any $0 < \nu < \frac{n-8}{2}$.
\item If $n \geq 11$, then $|\mathrm{Weyl}_{g_i}(0)|\lambda_i^{2} + |\nabla \mathrm{Weyl}_{g_i}(0)| \lambda_i$ is bounded.
\end{enumerate}
\end{theorem}

As pointed out earlier, in view of Marques \cite{Marques09-CVPDE} and Gong, Li and Matos \cite{GongLiMatos26}, higher derivatives of the Weyl tensor do not decay in general for large dimensions $n$. The analytic framework developed in Sections \ref{Sec:SSB} and \ref{Sec:UB} applies to higher-order Taylor jets and may be used to establish further decay estimates under suitable geometric condition(s). We do not pursue this direction here.

We give some ideas of the proof of Theorem \ref{Thm:Comp}. We will focus on the case $n \geq 11$. The lower-dimensional cases require additional technical arguments and are omitted in this introduction. Let $j \in \{2,3\}$ be such that
\begin{equation}
\omega_{i,j} := \sum_{\ell = 0}^{j-2} |\nabla^\ell \mathrm{Weyl}_{g_i}(0)|\lambda_i^{j-2-\ell} \text{ is bounded}.
	\label{Eq:WDj}
\end{equation}
Note that this holds for $j = 2$. The goal is to show that $\omega_{i,j} \lambda_i$ is bounded. Assume for a contradiction that $\omega_{i,j} \lambda_i \rightarrow \infty$.

An important ingredient in our analysis is a sharp quantitative description of $w_i$, which we now outline. Without loss of generality, we assume the normalization
\begin{equation}
f(2, \ldots, 2) = 1.
	\label{f-normalization}
\end{equation}
Then, when $g = \delta$ is the Euclidean metric, the fully nonlinear Yamabe equation has special solutions
\[
W_R(x) = W_R(|x|) = R^2 +  \frac{|x|^2}{R^2}, \quad R > 0,
\]
where $|\cdot|$ is the Euclidean norm. In fact,
\[
A_{W_R^{-2}\delta} = 2W_R^{-2}\delta.
\]
If we define 
\begin{equation}
\tilde w_i(x) := \lambda_i  w_i(x/\lambda_i) \text{ for } |x| \leq \lambda_i,
	\label{Eq:twiDef}
\end{equation}
and set $W = W_1$, then, by available Liouville-type theorems and derivative estimates, there exists $\hat r_i \rightarrow \infty$ such that, after passing to a subsequence,
\[
\|\tilde w_i - W\|_{C^0(\bar B_{\hat r_i}(0))} \rightarrow 0.
\]
In our proof of Theorem \ref{Thm:Comp}, we require a rather precise quantitative version of this convergence. We show that there exists a correction $W_i^{(j)}$ of $W$ such that, with respect to certain weighted $C^0$-norms on $\bar B_{\hat r_i}(0)$,
\begin{equation}
\begin{minipage}{.85\textwidth}
$\tilde w_i - W_i^{(j)}$ and $f(\lambda(A_{(W_i^{(j)})^{-2}\tilde g_i})) - 1$ are of order $O(\lambda_i^{-2j}\omega_{i,j}^{2})$,
\end{minipage}
\label{Eq:RateIntro}
\end{equation}
while $W - W_i^{(j)}$ is of order $O(\lambda_i^{-j} \omega_{i,j})$. See Proposition \ref{Prop:RateXj}.

Compared to available proofs of compactness for the $\sigma_1$-Yamabe problem mentioned earlier, a novel point in our argument concerns the fact that we do not rely on a Pohozaev identity. We note that such an identity is only available for the $\sigma_k$-Yamabe problem (Viaclovsky \cite{Viac00-AMS}, Han \cite{Han06}, Li and Nguyen \cite[Lemma 5.8]{LiNgGreen}). Instead, we use the $C^0$ rate of convergence result \eqref{Eq:RateIntro} to obtain a linear elliptic equation in the limit, say $L_* w_* = f_*$ on $\RR^n$, where $f_*$ is non-trivial due to the assumption $\omega_{i,j} \lambda_i \rightarrow\infty$. It turns out that the elliptic operator $L_*$ has a non-trivial kernel, and hence, under suitable growth of $w_*$ and $f_*$ at infinity, $f_*$ must satisfy a certain compatibility condition by the Fredholm alternative. A technical subtlety in our argument is that, while we establish two-sided bounds on $f_*$, we only obtain a one-sided bound on $w_*$. The Fredholm alternative then yields the integral inequality:
\begin{equation}
\int_{\RR^n} f_* (x) (|x|^2 - 1) W^{-n-1}\,dx \leq 0.
	\label{Eq:FAIntr}
\end{equation}
When $n \geq 11$, it is shown that \eqref{Eq:FAIntr} does not hold for $j = 2$ and $j = 3$, proving statement (v). Our approach bypasses the use of a Pohozaev identity altogether, even for the $\sigma_1$-Yamabe problem.

\section{Outline of proof and structure of paper}\label{Sec:Outline}

We now give a detailed outline of the proof of Theorem \ref{Thm:Comp} described in the introduction. Recall that $\{g_i\}$ is a sequence of Riemannian metrics on $\bar B = \bar B_{1}(0) \subset \RR^n$ which converges smoothly to some smooth metric $g_\infty$ on $\bar B$ and that $\{w_i\} \subset C^\infty(\bar B)$ is a sequence of smooth functions satisfying the fully nonlinear Yamabe equation \eqref{Eq:s2Yi} and the blow-up condition \eqref{Eq:wiBl}. 

Define
\begin{equation}
\tilde g_i(x) := g_i(x/\lambda_i) \text{ for } |x| \leq \lambda_i.
	\label{Eq:tgiDef}
\end{equation}
Then the function $\tilde w_i$ defined in \eqref{Eq:twiDef} satisfies
\begin{equation}
f(\lambda(A_{\tilde w_i^{-2}\tilde g_i})) = 1, \quad \lambda(A_{\tilde w_i^{-2} \tilde g_i}) \in \Gamma, \quad  \text{ and }  \tilde w_i > 0 \text{ in } B_{\lambda_i}
	\label{Eq:ts2Yi}
\end{equation}
and
\[
\tilde w_i(0) = 1 , \nabla \tilde w_i(0) = 0 \text{ and } \inf_{B_{\lambda_i}} \tilde w_i \geq \frac{1}{C_0}.
\]
Recall that we assume the normalization \eqref{f-normalization}.

\medskip
\noindent\underline{Preliminary set-up:} We work in a normal coordinate system $\{x_1, \ldots, x_n\}$ for $g_i$ at the origin. By a slight abuse of notation, we also use $\{x_1, \ldots, x_n\}$ as a normal coordinate system for $\tilde g_i$. In particular, $\tilde g_i^{ab} x_a = x_b$, $(\tilde g_i)_{ab} x_a = x_b$, and $|x|^2 = \tilde g_i^{ab}x_a x_b$. Replacing $g_i$ by a suitable conformal metric, we may also assume that $\{x_1, \ldots, x_n\}$ is conformal normal (see \cite{Cao91-TrAMS, Lee-Parker}) so that, for some $j \geq 2$ to be fixed later,
\[
\det g_i(x) = 1 + O(1)|x|^{2j+4},
\]
where the implicit constant in the $O(1)$ term depends only on $n$ and an upper bound for $\|g_i\|_{C^{2j+5}(\bar B)}$. (Under a sufficient regularity assumption, it was shown in \cite{Cao91-TrAMS} that one can obtain $\det g_i(x) = 1$, but we will not need this stronger construction.) We also assume without loss of generality that
\[
|g_i - I| + |g_i^{-1} - I| < \frac{1}{10} \text{ in } B.
\]

Let us write
\begin{align*}
g_i(x) &= \exp(h_i(x)) \text{ where $h_i$ is a symmetric $(0,2)$ tensor},\\
h_i(x) &= h_i^{(2)}(x) + h_i^{(3)}(x) + h_i^{(4)}(x)  + \ldots
\end{align*}
where $h_i^{(\ell)}(x)$ is the homogeneous polynomial of degree $\ell$ arising in the Taylor development of $h_i$ at $x = 0$. In normal coordinates as above, we have
\begin{align*}
(h_i^{(2)})_{ab}(x) &= -\frac{1}{3} \mathrm{Riem}(g_i)_{acbd}(0) x_c x_d,\\
(h_i^{(3)})_{ab}(x) &= -\frac{1}{6}  \nabla_e \mathrm{Riem}(g_i)_{acbd}(0) x_c x_d x_e,%\\
\end{align*}
where $\mathrm{Riem}(g_i)$ is the Riemann tensor of $g_i$. We also write
\begin{align*}
(h_i^{(\ell)})_{ab} (x) &= \sum_{|\alpha| = \ell} H_{i,ab,\alpha}^{(\ell)} x^\alpha, \\
\|h_i^{(\ell)}\| &= \Big(\sum_{1 \leq a,b \leq n} \sum_{|\alpha| = \ell} \frac{\alpha!}{\ell!} (H_{i,ab,\alpha}^{(\ell)})^2\Big)^{1/2},\\
\hat h_i^{(j)} &= \sum_{\ell=2}^j \lambda_i^{j-\ell} h_i^{(\ell)}, \qquad j \geq 2.
\end{align*}
Note that if we write $\tilde h_i(x) = h_i(x/\lambda_i)$, then $\lambda_i^{-j}\hat h_i^{(j)}$ is the Taylor truncation of order $j$ of $\tilde h_i$ at the origin. 

Define
\[
\eta_{i,j} := \sum_{\ell = 2}^j \lambda_i^{j - \ell} \|h_i^{(\ell)}\|.
\]
We note that $\eta_{i,2}$ is bounded as $i \rightarrow \infty$ (due to the convergence of $g_i$). Except in dimensions $n = 6, 8$, the conclusion of Theorem \ref{Thm:Comp} amounts to decay estimates for $\eta_{i,2}$ and, when $n \geq 9$, for $\eta_{i,3}$ at rates given by certain negative powers of $\lambda_i$ as $i \rightarrow \infty$. Our strategy is thus to assume 
\begin{equation}
\eta_{i,j} \leq C_1
	\label{Eq:hiSize}
\end{equation}
and aim to establish a decay property for $\eta_{i,j}$. Note that, once $\eta_{i,j} \leq C\lambda_i^{-1}$ is established, one has $\eta_{i,j+1} \leq C$, and one can iterate the argument.

(We note that $\eta_{i,j}$ and the quantity $\omega_{i,j}$ defined by \eqref{Eq:WDj} in the introduction are equivalent for $j = 2,3$.)

\medskip
\noindent\underline{Step 1:} We establish the rate of convergence of $\tilde w_i$ to $W$.

A computation shows that, 
\[
R_{W^{-2}\tilde g_i}
	= 4n(n-1) 
		+ O(1)\lambda_i^{-j} \eta_{i,j}(|x|^2 + |x|^{j+2})  + O(1) \lambda_i^{-j-1}W^2 |x|^{j-1}.
\]
We follow a procedure in \cite{KMS09, LiZhang07} to obtain a correction 
\[
W_i^{(j)} = W + O(1)  \lambda_i^{-j} \eta_{i,j} (|x|^2 + |x|^{j+2}) + O(1) \lambda_i^{-j-1} (|x|^2 + |x|^{j+3})
\]
such that
\begin{multline}
R_{(W_i^{(j)})^{-2}\tilde g_i}
	= 4n(n-1) 
		+ O(1) \lambda_i^{-2j}\eta_{i,j}^2  (|x|^2 + |x|^{2j+2})\\
		+ O(1) \lambda_i^{-2j-2} (|x|^2 + |x|^{2j+4}) 
		\text{ for } |x| \leq O(1)\lambda_i.
	\label{Eq:RWijS2}
\end{multline}
See Subsection \ref{SSec:WLC}.

We establish:
\begin{proposition}\label{Prop:RateXj}
Let $n \geq 7$, $\nu \in (0,1]$ and $\{g_i\}$ be a sequence of Riemannian metrics on the closed unit ball $\bar B \subset \RR^n$ which converges smoothly to some smooth metric $g_\infty$ on $\bar B$. Suppose \eqref{Eq:hiSize} holds for some $2 \leq j < \frac{n-2-2\nu}{2}$ and $C_1 > 0$. Let $W_i^{(j)}$ be given by \eqref{Eq:Wmdef} in Subsection \ref{SSec:WLC}. Suppose that $w_i \in C^\infty(\bar B)$ satisfies \eqref{Eq:s2Yi} and \eqref{Eq:wiBl} for some $C_0 > 0$ and let $\tilde w_i$ and $\tilde g_i$ be defined by \eqref{Eq:twiDef} and \eqref{Eq:tgiDef}.  Then there exists a constant $C$ depending only on $n$, $(f,\Gamma)$, an upper bound for $\|g_i\|_{C^{2j+5}(\bar B)}$, $C_0$, $C_1$ and $\nu$ such that the following estimate holds for all sufficiently large $i$:
\begin{equation}
\tilde w_i(x) -  W_i^{(j)}(x)  \leq C\lambda_i^{-2j}( \eta_{i,j} + \lambda_i^{-\nu})^2  (1 + |x|^{2j+2 + 2\nu}) \text{ for }  |x| \leq \frac{1}{C} \lambda_i .
	\label{Eq:RateUpj}
\end{equation}
Moreover, there exist $\hat r_i \rightarrow \infty$ and a positive non-decreasing function $\Psi: [0,\infty) \rightarrow (0,\infty)$ depending only on $n$, $j$ and $\nu$ such that
\begin{equation}
\tilde w_i(x) -   W_i^{(j)} (x)  \geq - C\lambda_i^{-2j}( \eta_{i,j} + \lambda_i^{-\nu})^2  \Psi(|x|) \text{ for }  |x| \leq \hat r_i.
	\label{Eq:RateLowj}
\end{equation} 
\end{proposition}

See also Proposition \ref{Prop:RateXj2} for a variant in the case $n = 6$, $j = 2$ and $\nu = 0$, and Proposition \ref{Prop:RateXj2n8} for a variant in the case $n = 8$, $j = 2$ and $\nu = 1$.
 
A starting point of the proof is that $W_i^{(j)}$ satisfies (see Lemma \ref{Lem:skW} in Section \ref{Sec:SSB})
\begin{multline}
f(\lambda(A_{(W_i^{(j)})^{-2} \tilde g_i}) )
	= 1 + 
	 O(1) \lambda_i^{-2j}\eta_{i,j}^2  (1 + |x|^{2j+4})\\
		+ O(1) \lambda_i^{-2j-2} (1 + |x|^{2j+6})
		 \text{ for } |x| \leq O(1)\lambda_i^{\frac{j}{j+2}},
	\label{Eq:Sec2Step2-1}
\end{multline}
while $f(\lambda(A_{\tilde w_i^{-2}\tilde g_i})) = 1$. A natural idea is therefore to perturb $W_i^{(j)}$ to a continuous family of barriers so as to trap $\tilde w_i$. This leads to two difficulties in our construction of barriers: (i) the range $|x| \leq O(1)\lambda_i^{\frac{j}{j+2}}$ in \eqref{Eq:Sec2Step2-1} is much smaller than the desired range $|x| \leq O(1)\lambda_i$ and (ii) we have only been able to construct barriers when $|x| > C \gg 1$. 

Let us explain how we overcome the above difficulties to prove the upper bound \eqref{Eq:RateUpj}. By the concavity and the homogeneity of $f$, we have
\[
R_{\tilde w_i^{-2}\tilde g_i}
	\geq 4n(n-1) \text{ for } |x| \leq \lambda_i.
\]
Therefore, we may use \eqref{Eq:RWijS2} to perturb $W_i^{(j)}$ to obtain upper barriers for $\tilde w_i$ in the range $1 \ll C \leq |x| \leq O(1)\lambda_i$. Using this, we show that there exists $R_0 \gg 1$ such that, with $\omega_i = \|(\tilde w_i - W_i^{(j)})^+\|_{C^0(B_{R_0})}$ and for $R_0 \leq |x| \leq \lambda_i/C$,
\[
\tilde w_i(x) - W_i^{(j)}(x)
	 \lesssim \max\{\omega_i, \lambda_i^{-2j}(\eta_{i,j} + \lambda_i^{-\nu})^2\} (1 + |x|^{2j+2+2\nu}).
\]
To prove \eqref{Eq:RateUpj}, it remains to show $\omega_i \lesssim \lambda_i^{-2j}(\eta_{i,j} + \lambda_i^{-\nu})^2$. Let $L_*$ be the linearized operator of the Euclidean fully nonlinear Yamabe operator at $W$. If $\frac{\omega_i}{\lambda_i^{-2j}(\eta_{i,j} + \lambda_i^{-\nu})^2}$ is unbounded, then it can be shown that $\frac{\tilde w_i - W_i^{(j)}}{\omega_i}$ converges in $C^{1,\alpha}_{\rm loc}(\RR^n)$ to a limit $w_*$ satisfying
\[
\begin{cases}
L_* w_* = 0 \text{ on } \RR^n,\\
w_* \not\equiv 0, w_*(0) = 0, \nabla w_*(0)= 0,\\
\end{cases}
\]
and
\[
w_*(x) \leq C(1 + |x|^{2j+2+2\nu}).
\]
An argument shows that no such function $w_*$ exists, and this proves \eqref{Eq:RateUpj}. 

We now turn to the lower bound \eqref{Eq:RateLowj}. Since we have not been able to construct suitable lower barriers, we use a different idea. By available Liouville-type theorems and derivative estimates, one can select $\hat r_i \rightarrow \infty$ such that $\tilde w_i$ is close to $W$ up to second derivatives in $B_{\hat r_i}$. By \eqref{Eq:Sec2Step2-1}, 
\begin{multline}
f(\lambda(A_{\tilde w_i^{-2}\tilde g_i}))- f(\lambda(A_{(W_i^{(j)})^{-2} \tilde g_i})) = O(1) \lambda_i^{-2j}\eta_{i,j}^2  (1 + |x|^{2j+4})\\
		+ O(1) \lambda_i^{-2j-2} (1 + |x|^{2j+6})  \text{ in } B_{\hat r_i}.
	\label{Eq:Sec2Step2-5}
\end{multline}
In such a ball, because of the closeness of $\tilde w_i$ and $W_i^{(j)}$ to $W$ and $\tilde g_i$ to the Euclidean metric, the nonlinear operator on the left-hand side of \eqref{Eq:Sec2Step2-5} is more or less a linear operator for $\tilde w_i - W_i^{(j)}$, and we use the weak Harnack inequality and the upper bound \eqref{Eq:RateUpj} to deduce a lower bound for $\tilde w_i - W_i^{(j)}$.

\medskip
\noindent\underline{Step 2:} We prove the decay of $\eta_{i,j}$, which gives Theorem \ref{Thm:Comp}.

We assume that \eqref{Eq:hiSize} holds for $j = 2$ or $j = 3$. Let $\nu \in (0,1]$ be such that $n > 2j + 2 + 2\nu$ and assume by contradiction that $\eta_{i,j} \lambda_i^\nu \rightarrow \infty$.  Using Proposition \ref{Prop:RateXj}, \eqref{Eq:Sec2Step2-1} and \eqref{Eq:Sec2Step2-5}, one can show that $\frac{\tilde w_i - W_i^{(j)}}{\lambda_i^{-2j} \eta_{i,j}^2}$ converges to some limit $w_*$ which satisfies a linear elliptic equation, namely $L_* w_* = f_*$ on $\RR^n$ where $L_*$ is the linearized operator of the fully nonlinear Yamabe operator at $W$ with respect to the Euclidean metric. In addition, $w_* \leq O(1)(1 + |x|^{2j+2+2\nu})$ and $f_*(x) = O(1)(1+|x|^{2j+4})$. Moreover, if $2j + 4 \geq n$, then as $n > 2j + 2 + 2\nu$, the structure of $f_*$ and the equation $L_* w_* = f_*$ implies that in fact $f_*(x) = O(1)(1+|x|^{2j+2})$. As mentioned earlier in the introduction, the operator $L_*$ has a non-trivial kernel, and under the above one-sided bound on $w_*$ and two-sided bounds on $f_*$, the Fredholm alternative implies that $f_*$ must satisfy the integral inequality \eqref{Eq:FAIntr}. The fact that $\eta_{i,j} \lambda_i^\nu \rightarrow \infty$ implies that \eqref{Eq:FAIntr} in fact fails, amounting to a contradiction.

The rest of the paper is structured as follows. In Section \ref{Sec:SSB}, we compute an asymptotic expansion of the Schouten tensor of $W^{-2} \tilde g_i$ as $i \rightarrow \infty$, define the correction $W_i^{(j)}$ of $W$, and perturb $W_i^{(j)}$ to obtain suitable upper barrier functions for the fully nonlinear Yamabe equation on balls of radii $O(\lambda_i)$ with respect to  $\tilde g_i$.  We then prove Proposition \ref{Prop:RateXj} together with its low-dimensional variants Propositions \ref{Prop:RateXj2} and \ref{Prop:RateXj2n8} in Section \ref{Sec:UB}. In Section \ref{Sec:Comp}, we use these rate of convergence results together with the Fredholm alternative to prove Theorem \ref{Thm:Comp}.

\section{Barrier constructions}\label{Sec:SSB}

As mentioned in Section \ref{Sec:Outline}, an important ingredient in our treatment is the construction of (upper) barriers that are perturbations of $W$. The computations in this section, though important, are somewhat tedious. On a first reading, the reader may want to read only the statements of Lemmas \ref{Lem:skW} and \ref{Lem:WBarrier1} and skip their proofs.

Recall that $\{g_i\}$ is a sequence of Riemannian metrics on $\bar B$ which converges smoothly to a smooth metric $g_\infty$ on $\bar B$. Recall also the normalization \eqref{f-normalization} and the rescaled metric $\tilde g_i(x) = g_i(x/\lambda_i)$ defined for $|x| \leq \lambda_i$. Recall the conformal normal coordinate system $\{x_1, \ldots, x_n\}$ in Section \ref{Sec:Outline} and the relevant notation.

We will assume throughout this section that \eqref{Eq:hiSize} holds for some $j \geq 2$ and $C_1 > 0$.

Unless otherwise stated, $O(1)$ denotes a term which is bounded by a constant depending only on $n$, $(f,\Gamma)$, $j$, an upper bound for $\|g_i\|_{C^{2j+5}(\bar B)}$ and the constant $C_1$ in \eqref{Eq:hiSize}. Likewise, $C$ will denote a generic constant that varies from line to line but depends only on $n$, $(f,\Gamma)$, $j$, an upper bound for  $\|g_i\|_{C^{2j+5}(\bar B)}$ and $C_1$.

Note that \eqref{Eq:hiSize} implies
\begin{equation}
|\tilde g_i - I| + |\tilde g_i^{-1} - I| + |\tilde h_i| = O(1) \lambda_i^{-j}\eta_{i,j}(|x|^2 + |x|^j) + O(1) \lambda_i^{-j-1}|x|^{j+1} \text{ for } |x| \leq \lambda_i.
	\label{Eq:gd-1}
\end{equation}

{\bf Convention.} We will work only with the above coordinate system. In particular, we will view tensors as multi-dimensional matrices and forget their tensorial properties. In particular, the notation $|T|$ for a tensor $T$ will mean its Frobenius norm.

{\bf Convention.} For a function $\psi$, by $\nabla \psi$ and $|\nabla \psi|$ we mean the gradient of $\psi$ and its Euclidean norm. Likewise, by $\nabla^2 \psi$ and $|\nabla^2 \psi|$  we mean the Hessian matrix of $\psi$ and its Frobenius norm.

{\bf Notation.} For a function $w$, let $A_{\tilde g_i}[w]$ denote the symmetric square matrix with entries
\[
(A_{\tilde g_i}[w])_{ab} = w^2 (\tilde g_i^{-1/2})_{ac} (A_{w^{-2}\tilde g_i})_{cd}(\tilde g_i^{-1/2})_{db}.
\]
Note that $\lambda(A_{w^{-2} \tilde g_i})$ is the vector of eigenvalues of the matrix $A_{\tilde g_i}[w]$.

\subsection{The Ricci tensor and the scalar curvature of $\tilde g_i$}

Recall that the linearizations of the Ricci tensor and the scalar curvature operator at the Euclidean metric, acting on a symmetric $(0,2)$-tensor $s$, are given by (see, e.g., \cite[Theorem  1.174]{Besse}):
\begin{align*}
(\mathrm{DRic}_\delta(s))_{ab} 
	&= \frac{1}{2} \big(\partial_c \partial_a s_{cb} + \partial_c \partial_b s_{ca} - \Delta s_{ab} - \partial_a \partial_b \tr (s)\big),\\
\mathrm{DR}_\delta(s)
	&= \partial_a \partial_b s_{ab} - \Delta \tr(s).
\end{align*}
Hence, the linearization of the Schouten tensor at the Euclidean metric is given by:
\begin{align*}
(\mathrm{DA}_\delta(s))_{ab} 
	&= \frac{1}{n-2} \Big[(\mathrm{DRic}_\delta(s))_{ab}  - \frac{1}{2(n-1)} \mathrm{DR}_\delta(s) \delta_{ab}\Big].
\end{align*}
Recall also the second variation of the scalar curvature operator at the Euclidean metric, acting on a symmetric $(0,2)$-tensor $s$, is given by (see, e.g., \cite[Section 7]{FischerMarsden75}):
\begin{align*}
\mathrm{D^2R}_\delta(s,s)
	&= -\frac{1}{2} |\nabla s|^2 
		+ \partial_c s_{ab} \partial_b s_{ac} + \Delta |s|^2 - 2 \partial_a \partial_b (s_{ac} s_{bc})	\\
		&\qquad
	- \frac{1}{2} |\nabla \tr(s)|^2 + 2 s_{ab} \partial_a \partial_b \tr(s) + 2 \partial_b s_{ab} \partial_a \tr(s) .
\end{align*}

For notational convenience, we introduce a quadratic differential operator $\mathrm{QR}_\delta$ acting on a symmetric $(0,2)$-tensor by
\begin{align*}
\mathrm{QR}_\delta(s) 
	&= \frac{1}{2} \frac{d^2}{dt^2}\Big|_{t = 0} R_{\exp(ts)} = \frac{1}{2} \mathrm{D^2R}_\delta(s,s) + \frac{1}{2} \mathrm{DR}_\delta(s^2)\\ 
	&= -\frac{1}{4} |\nabla s|^2 
		+ \frac{1}{2}\partial_c s_{ab} \partial_b s_{ac} 
		- \frac{1}{2}\partial_a \partial_b (s_{ac} s_{bc})\\
		&\qquad
	- \frac{1}{4} |\nabla \tr(s)|^2 + s_{ab} \partial_a \partial_b \tr(s) + \partial_b s_{ab} \partial_a \tr(s) .
\end{align*}

For a function $\beta$ defined on $\RR^n$, define
\begin{align}
\pi_0 \beta(x) 
	&= \frac{1}{|\mathbb{S}^{n-1}|}\int_{\mathbb{S}^{n-1}} \beta(|x|\theta) dS(\theta),\label{Eq:pi0}\\
\pi_1 \beta(x) 
	&= \frac{n}{|\mathbb{S}^{n-1}|} \sum_{a=1}^n \frac{x_a}{|x|} \int_{\mathbb{S}^{n-1}} \beta(|x|\theta) \theta_a dS(\theta).
	\label{Eq:pi1}
\end{align}
We note that, when $s$ is radial (i.e., $x_a s_{ab} = 0$) and trace-free,
\[
\pi_0\mathrm{QR}_\delta(s)(x) = -\frac{1}{4|\mathbb{S}^{n-1}|}\int_{\mathbb{S}^{n-1}} (|\nabla s|^2 - 2|\nabla \cdot s|^2)(|x|\theta) dS(\theta). 
\]

Similar to \cite[Lemma 2.1]{AmbrosettiMalchiodi} and \cite[Proposition 26]{Brendle08}, we have: 
\begin{lemma}\label{Lem:SchoutenExpansion}
Assume \eqref{Eq:hiSize} holds for some $j \geq 2$. For $|x| \leq \lambda_i$, we have 
\begin{align*}
\mathrm{Ric}(\tilde g_i)
	&=   \lambda_i^{- j}  \mathrm{DRic}_\delta (\hat h_i^{(j)})
		+ O(1)\lambda_i^{-j-1}|x|^{j-1}
		 + O(1) \lambda_i^{-2j}\eta_{i,j}^2  |x|^2 
		\\
	&=   \lambda_i^{- j-1}  \mathrm{DRic}_\delta (\hat h_i^{(j+1)})
		 + O(1)\lambda_i^{-j-2}|x|^{j}
		 + O(1) \lambda_i^{-2j}\eta_{i,j}^2  |x|^2 
		,	\\
R_{\tilde g_i}
	&=   \lambda_i^{-2j-1} \mathrm{DR}_\delta (\hat h_i^{(2j+1)}) + \lambda_i^{-2j}\mathrm{QR}_\delta(\hat h_i^{(j)})\\
		 &\qquad
		  + O(1)\lambda_i^{-2j-1} \eta_{i,j} (|x|^{j+1} + |x|^{2j-1})
		+ O(1)\lambda_i^{-2j-2}|x|^{2j}
		 + O(1)\lambda_i^{-3j}\eta_{i,j}^3 |x|^4\\
	&=   \lambda_i^{-2j-3} \mathrm{DR}_\delta (\hat h_i^{(2j+3)}) + \lambda_i^{-2j-2}\mathrm{QR}_\delta(\hat h_i^{(j+1)})\\
		 &\qquad
		  + O(1)\lambda_i^{-2j-2} \eta_{i,j} (|x|^{j+2} + |x|^{2j})
		  + O(1)\lambda_i^{-2j-3} |x|^{2j+1}
		 + O(1)\lambda_i^{-3j}\eta_{i,j}^3 |x|^4.
\end{align*}
\end{lemma}

\begin{proof} 
Recall that $\tilde g_i = \exp(\tilde h_i)$. The conclusion follows from \eqref{Eq:gd-1} and the Taylor expansions
\begin{align*}
\mathrm{Ric}(\tilde g_i) 
	&= \mathrm{DRic}_\delta(\tilde h_i) +  O(1)(|\tilde h_i||\nabla^2 \tilde h_i| + |\nabla \tilde h_i|^2),\\
R_{\tilde g_i}
	&= \mathrm{DR}_\delta(\tilde h_i) + \mathrm{QR}_\delta(\tilde h_i) + O(1)(|\tilde h_i|^2|\nabla^2 \tilde h_i| + |\tilde h_i| |\nabla \tilde h_i|^2).
\end{align*}
\end{proof}

\begin{remark}\label{Rem:div2h}
We note that
\begin{align*}
\mathrm{DRic}_\delta(h_i^{(2)}) 
	&= 0,\\
\mathrm{DRic}_\delta(h_i^{(3)}) 
	&= -\frac{3}{4} \Delta h_i^{(3)} = \nabla_c \mathrm{Ric}(g_i)_{ab}(0) x_c,\\
\mathrm{DR}_\delta(h_i^{(2)}) &= \mathrm{DR}_\delta(h_i^{(3)}) = 0.
\end{align*}
\end{remark}

These are consequences of the following identities:
\begin{align*}
\partial_b (h_i^{(2)})_{ab} &=  \frac{1}{3} \mathrm{Ric}(g_i)_{ac}(0) x_c = 0,\\
\Delta (h_i^{(2)})_{ab}(x) &= -\frac{2}{3}  \mathrm{Ric}(g_i)_{ab}(0) = 0,\\
\partial_b (h_i^{(3)})_{ab} &= \frac{1}{3} \nabla_d \mathrm{Ric}(g_i)_{ac}(0)   x_c x_d - \frac{1}{6} \nabla_a \mathrm{Ric}_{cd} x_c x_d,\\
\partial_b \partial_a (h_i^{(3)})_{ab} &=  \frac{1}{3} \nabla_c R_{g_i}(0) x_c   = 0,\\
\partial_c \partial_b(h_i^{(3)})_{ab} &= \frac{1}{3} \nabla_d \mathrm{Ric}(g_i)_{ac}(0)     x_d +  \frac{1}{3} \nabla_c \mathrm{Ric}(g_i)_{ad}(0)   x_d   - \frac{1}{3} \nabla_a \mathrm{Ric}_{cd}  x_d,\\
\Delta (h_i^{(3)})_{ab}(x) &= -\frac{4}{3}  \nabla_c \mathrm{Ric}(g_i)_{ab}(0) x_c.
\end{align*}

\begin{remark}\label{Rem:QRh}
We have
\begin{align*}
\pi_0\mathrm{QR}_\delta(h_i^{(2)}) (x)
	&= -\frac{1}{n} \|h_i^{(2)}\|^2 |x|^2,\\
\pi_0\mathrm{QR}_\delta(h_i^{(3)}) 
	&= -\frac{9}{2n(n+2)}\|h_i^{(3)}\|^2|x|^4.
\end{align*}
\end{remark}

These follow from the following consequences of Remark \ref{Rem:div2h}:
\begin{align*}
\int_{\mathbb{S}^{n-1}} |\nabla h_i^{(2)}|^2  dS
	&= \frac{4|\mathbb{S}^{n-1}|}{n} \|h_i^{(2)}\|^2,\\
\int_{\mathbb{S}^{n-1}} |\nabla h_i^{(3)}|^2  dS
	&= \frac{|\mathbb{S}^{n-1}|}{n(n+2)} \Big(18\|h_i^{(3)}\|^2 +\frac{4}{9}|\nabla \mathrm{Ric}(g_i)(0)|^2\Big),\\
\int_{\mathbb{S}^{n-1}} |\nabla \cdot h_i^{(3)}|^2  dS
	&= \frac{2|\mathbb{S}^{n-1}|}{9n(n+2)} |\nabla \mathrm{Ric}(g_i)(0)|^2.
\end{align*}

\subsection{Estimate for the Schouten tensor of $W^{-2} \tilde g_i$} 

We compute
\begin{align*}
(\tilde g_i^{-1/2} A_{\tilde g_i}[W]\tilde g_i^{1/2} )_{ab} 
	&= \tilde g_i^{ac} W( \partial_b \partial_c W - \Gamma(\tilde g_i)^{d}_{bc} \partial_d W) - \frac{1}{2} |dW|_{\tilde g_i}^2 \delta_{ab} + W^2 \tilde g_i^{ac} (A_{\tilde g_i})_{bc}\\
	&= 2\delta_{ab} 
		+ 2 W [(\tilde g_i^{ac} - \delta_{ac})   \delta_{bc}  
			-  \tilde g_i^{ac}    \Gamma(\tilde g_i)^{d}_{bc}    x_d ]
			+  W^2 \tilde g_i^{ac} (A_{\tilde g_i})_{bc},
\end{align*}
and
\begin{align*}
(\tilde g_i^{ac} - \delta_{ac})   \delta_{bc}  
			- \tilde g_i^{ac}   \Gamma(\tilde g_i) ^{d}_{bc}    x_d 
	&=\frac{1}{2}x_d  \tilde g_i^{ac}  \partial_d (\tilde g_i)_{bc}.
\end{align*}
Therefore
\[
A_{\tilde g_i}[W] =  2I  + Z_i \quad \text{ with } \quad Z_i = W  x_d  \tilde g_i^{-1/2}  \partial_d \tilde g_i  \tilde g_i^{-1/2} +  W ^2  A_{\tilde g_i}[1].
\]
Define
\[
\hat Z_i^{(\ell)}
	=	W   x_d \partial_d \hat h_i^{(\ell)}
		+ W^2 \mathrm{DA}_\delta(\hat h_i^{(\ell)}), \quad \ell = j, j+1.
\]

\begin{lemma}\label{Lem:ZCNC}
Assume that \eqref{Eq:hiSize} holds for some $j \geq 2$. Then, for $|x| \leq \lambda_i $,
\begin{align*}
Z_i 
	&= \lambda_i^{-j} \hat Z_i^{(j)} 
		 + O(1)\lambda_i^{-j-1}W^2 |x|^{j-1}  
		 + O(1) \lambda_i^{-2j} \eta_{i,j}^2  W^2 |x|^2 	\\
	&= \lambda_i^{-j-1} \hat Z_i^{(j+1)} 
		 + O(1)\lambda_i^{-j-2}W^2 |x|^{j}  
		 + O(1) \lambda_i^{-2j} \eta_{i,j}^2  W^2 |x|^2 
		    ,\\
\tr(Z_i) 
	&=  \frac{1}{2(n-1)}\lambda_i^{-2j-1} W^2 \mathrm{DR}_\delta(\hat h_i^{(2j+1)}) +  \frac{1}{2(n-1)}\lambda_i^{-2j} W^2\mathrm{QR}_\delta(\hat h_i^{(j)})\\
		 &\qquad 
		  + O(1)\lambda_i^{-2j-1} \eta_{i,j}  (|x|^{j+1} + |x|^{2j+3})
		 + O(1)\lambda_i^{-2j-2} W^2 |x|^{2j}\\
		 &\qquad
		 + O(1)\lambda_i^{-3j}\eta_{i,j}^3 W^2 |x|^4\\
	&= \frac{1}{2(n-1)}\lambda_i^{-2j-3} W^2 \mathrm{DR}_\delta (\hat h_i^{(2j+3)}) 
		+ \frac{1}{2(n-1)}\lambda_i^{-2j-2} W^2 \mathrm{QR}_\delta(\hat h_i^{(j+1)})\\
		 &\qquad
		  + O(1)\lambda_i^{-2j-2} \eta_{i,j}   (|x|^{j+2} + |x|^{2j+4})
		  + O(1)\lambda_i^{-2j-3} W^2 |x|^{2j+1}\\
		  &\qquad
		 + O(1)\lambda_i^{-3j}\eta_{i,j}^3 W^2 |x|^4.
\end{align*}
\end{lemma}

\begin{proof}
We drop the subscript $i$ for simplicity. We have
\begin{align*}
\tilde g^{ac}  \partial_d \tilde g_{bc}
	&= \delta_{ac}  \partial_d \tilde h_{bc} + O(|\tilde h| |\partial \tilde h|)\nonumber\\
	&= \lambda^{-j}   \partial_d \hat h^{(j)}_{ab} 
		+ O(1)\lambda^{-j-1} |x|^{j}
		 + O(1) \lambda^{-2j} \eta_j^2  |x|^3\\
	&= \lambda^{-j-1}   \partial_d \hat h^{(j+1)}_{ab} 
		+ O(1)\lambda^{-j-2} |x|^{j+1}
		 + O(1) \lambda^{-2j} \eta_j^2  |x|^3   ,
\nonumber\\
x_d \tilde g^{ac}  \partial_d \tilde g_{bc}
	&= \lambda^{-j}  x_d \partial_d \hat h^{(j)}_{ab}   
		+ O(1)\lambda^{-j-1} |x|^{j+1}
		 + O(1)\lambda^{-2j}\eta_j^2   |x|^4 \\
	&= \lambda^{-j-1}   x_d \partial_d \hat h^{(j+1)}_{ab} 
		+ O(1)\lambda^{-j-2} |x|^{j+2}
		 + O(1) \lambda^{-2j} \eta_j^2  |x|^4 ,\\
x_d \tilde g^{ac}  \partial_d \tilde g_{ac}
	&= x^d \partial_d \log\det \tilde g = O(1) \lambda^{-2j-3} |x|^{2j+3}.
\end{align*}
The desired formulae follow from the above identities and Lemma \ref{Lem:SchoutenExpansion}.
\end{proof}

\subsection{A scalar-curvature-based linear correction to $W$}\label{SSec:WLC}

A consequence of the first scalar curvature formula in Lemma \ref{Lem:SchoutenExpansion} is 
\begin{align*}
R_{W^{-2}\tilde g_i}
	&= 2(n-1)W \Delta_{\tilde g_i} W - n(n-1) |\nabla W|^2_{\tilde g_i} +  R_{\tilde g_i} W^2\\
	&= 4n(n-1) 
		+  \lambda_i^{-2j-1} W^2  \mathrm{DR}_\delta(\hat h_i^{(2j+1)}) +  \lambda_i^{-2j} W^2 \mathrm{QR}_\delta(\hat h_i^{(j)})\\
		 &\qquad
		  + O(1)\lambda_i^{-2j-1} \eta_{i,j} W^2 (|x|^{j+1} + |x|^{2j-1})
		  + O(1)\lambda_i^{-2j-2} W^2 |x|^{2j}\\
		 &\qquad	
		 + O(1)\lambda_i^{-3j}\eta_{i,j}^3 W^2 |x|^4 \text{ for } |x| \leq \lambda_i.
\end{align*}
Note that the terms $\lambda_i^{-2j-1} W^2  \mathrm{DR}_\delta(\hat h_i^{(2j+1)})$ and $\lambda_i^{-2j} W^2 \mathrm{QR}_\delta(\hat h_i^{(j)})$ are bounded by
\[
O(1) \lambda_i^{-j} \eta_{i,j}(|x|^2 + |x|^{j+2}) + O(1) \lambda_i^{-j-1} W^2|x|^{j-1},
\]
and hence are in general much larger than the remaining terms. We proceed by introducing a correction to $W$ to remove these two terms, see, e.g., \cite{KMS09, LiZhang07}.

Let
\[
L_* = W \Delta - 2n x \cdot \nabla + 2n.
\]
Observe that, for a smooth function $\psi$ and small $t \in \RR$, 
\begin{align*}
R_{(W + t\psi)^{-2}\delta} 
	&= 2(n-1) (W+ t\psi) \Delta (W + t\psi) - n(n-1) |\nabla(W + t\psi)|^2\\
	&= 4n(n-1) + 2(n-1) t L_* \psi + O(t^2).
\end{align*}
We therefore construct a correction to $W$ by solving an $L_*$-equation with a right-hand side chosen so as to remove as many unwanted terms on the right-hand side of $R_{W^{-2}\tilde g_i}$ as possible.

Now, recall that $\mathrm{DR}_\delta(\hat h_i^{(2j+1)}) = \partial_a \partial_b  (\hat h_i^{(2j+1)})_{ab}$, $\pi_0 \mathrm{DR}_\delta(\hat h_i^{(2j+1)}) = \pi_1 \mathrm{DR}_\delta(\hat h_i^{(2j+1)}) = 0$. Proposition \ref{Prop:LBVP} implies that, for
\begin{equation}
2 \leq j < 
\begin{cases} n/2   & \text{ if $n$ is even},\\
\infty &\text{ if $n$ is odd},
\end{cases}
	\label{Eq:jn/2}
\end{equation}
there exists a unique polynomial $\hat z_i^{(j)}$ of degree at most $2j + 3$ with $\pi_0 \hat z_i^{(j)} = \pi_1 \hat z_i^{(j)} = 0$ such that
\begin{equation}
L_* \hat z_i^{(j)}  = - \frac{1}{2(n-1)} \lambda_i^{-j-1} W^2  \mathrm{DR}_\delta(\hat h_i^{(2j+1)}) \text{ on } \RR^n.
	\label{Eq:zlEq}
\end{equation}
In addition,
\begin{multline}
|x|^2|\nabla^2 \hat z_i^{(j)}(x)|  
	+|x| |\nabla \hat z_i^{(j)}(x)|  + |\hat z_i^{(j)}(x)| \\
	\leq O(1)   \eta_{i,j} (|x|^2 + |x|^{j+2}) + O(1) \lambda_i^{-1} (|x|^2 + |x|^{j+3}) \text{ for } |x| \leq \lambda_i.
	\label{Eq:bz2m}
\end{multline}
Likewise, there exists a unique 
polynomial $\hat q_i^{(j)}$ of degree at most $2j + 2$ with $\pi_0 \hat q_i^{(j)} = \pi_1 \hat q_i^{(j)} = 0$ such that
\[
L_* \hat q_i^{(j)}  = - \frac{1}{2(n-1)} W^2 \big[\mathrm{QR}_\delta(\hat h_i^{(j)}) - (\pi_0 + \pi_1)\mathrm{QR}_\delta(\hat h_i^{(j)})\big] \text{ on } \RR^n,
\]
and $\hat q_i^{(j)}$ satisfies
\begin{equation}
|x|^2|\nabla^2 \hat q_i^{(j)}(x)|  
	+|x| |\nabla \hat q_i^{(j)}(x)|  + |\hat q_i^{(j)}(x)| 
	\leq O(1)   \eta_{i,j}^2 (|x|^2 + |x|^{2j+2})\text{ for } |x| \leq \lambda_i.
	\label{Eq:bq2m}
\end{equation}

We define our correction to $W$ to be 
\begin{equation}
W_i^{(j)} = W +  \lambda_i^{-j} \hat z_i^{(j )} + \lambda_i^{-2j} \hat q_i^{(j)}.
	\label{Eq:Wmdef}
\end{equation}
Note that, by \eqref{Eq:bz2m} and \eqref{Eq:bq2m}, $\lambda_i^{-j} |\hat z_i^{(j )}| + \lambda_i^{-2j} |\hat q_i^{(j)}|\leq \frac{1}{2} |x|^2$ and hence $W_i^{(j)} > 0$ for $|x| <\lambda_i/C$. Then
\begin{align}
R_{(W_i^{(j)})^{-2}\tilde g_i}
	&= 4n(n-1) + \lambda_i^{-2j} \widehat{\tilde R}_i^{(j)}\nonumber\\
		 &\quad
		  + O(1)\lambda_i^{-2j-1} \eta_{i,j}  (|x|^{j+1} + |x|^{2j+3})
		  + O(1)\lambda_i^{-2j-2}   (|x|^{j+1} + |x|^{2j+4})
		  \nonumber\\
		 &\quad
		  + O(1)\lambda_i^{-3j}\eta_{i,j}^3  |x|^2 
		  + O(1)\lambda_i^{-3j-3}  |x|^{2}\text{ for } |x| \leq \lambda_i/C,
	\label{Eq:RWij}
\end{align}
where
\begin{align}
\widehat{\tilde R}_i^{(j)}
	&= W^2 (\pi_0 + \pi_1)\mathrm{QR}_\delta(\hat h_i^{(j)})
		 - 2(n-1) W \partial_a \big[(\hat h_i^{(j)})_{ab} \partial_b \hat z_i^{(j)}\big]
		 	+ 2 W\partial_a \partial_b (\hat h_i^{(j)})_{ab} \hat z_i^{(j)}\nonumber\\
		&\qquad + 2(n-1) \hat z_i^{(j)} \Delta \hat z_i^{(j)} - n(n-1)|\nabla \hat z_i^{(j)}|^2\nonumber\\
	&= O(1) \eta_{i,j}^2  (|x|^2 + |x|^{2j+2})
		+ O(1) \lambda_i^{-2} (|x|^2 + |x|^{2j+4})
		 \text{ for } |x| \leq \lambda_i/C.
	\label{Eq:bRij}
\end{align}

If we use instead the second scalar curvature formula in Lemma \ref{Lem:SchoutenExpansion}, we have
\begin{align*}
R_{W^{-2}\tilde g_i}
	&= 4n(n-1) 
		+  \lambda_i^{-2j-3} W^2  \mathrm{DR}_\delta(\hat h_i^{(2j+3)}) +  \lambda_i^{-2j-2} W^2 \mathrm{QR}_\delta(\hat h_i^{(j+1)})\\
		 &\qquad
		   + O(1)\lambda_i^{-2j-2} \eta_{i,j}   (|x|^{j+2} + |x|^{2j+4})
		  + O(1)\lambda_i^{-2j-3} W^2 |x|^{2j+1}\\
		  &\qquad
		 + O(1)\lambda_i^{-3j}\eta_{i,j}^3 W^2 |x|^4 \text{ for } |x| \leq \lambda_i.
\end{align*}
Thus, provided
\begin{equation}
2 \leq
j   < 
\begin{cases} (n-2)/2   & \text{ if $n$ is even},\\
\infty &\text{ if $n$ is odd},
\end{cases}
	\label{Eq:j+1n/2}
\end{equation}
we can use $W_i^{(j+1)}$ as a correction to $W$. Note that
\begin{multline}
|x|^2|\nabla^2 \hat z_i^{(j+1)}(x)|  
	+|x| |\nabla \hat z_i^{(j+1)}(x)|  + |\hat z_i^{(j+1)}(x)| \\
	\leq O(1)  \lambda_i \eta_{i,j} (|x|^2 + |x|^{j+2}) + O(1)  (|x|^2 + |x|^{j+3}) \text{ for } |x| \leq \lambda_i.
	\label{Eq:bz2m+1}
\end{multline}
and
\begin{multline}
|x|^2|\nabla^2 \hat q_i^{(j+1)}(x)|  
	+|x| |\nabla \hat q_i^{(j+1)}(x)|  + |\hat q_i^{(j+1)}(x)| \\
	\leq O(1) \lambda_i^2  \eta_{i,j}^2 (|x|^2 + |x|^{2j+2})
		+ O(1) (|x|^2 +  |x|^{2j+4})\text{ for } |x| \leq \lambda_i.
	\label{Eq:bq2m+1}
\end{multline}
These estimates imply that $W_i^{(j+1)} > 0$ for $|x| <\lambda_i/C$ and 
\begin{align}
R_{(W_i^{(j+1)})^{-2}\tilde g_i}
	&= 4n(n-1) + \lambda_i^{-2j-2} \widehat{\tilde R}_i^{(j+1)}\nonumber\\
		 &\quad
		   + O(1)\lambda_i^{-2j-2} \eta_{i,j} (|x|^{j+2} + |x|^{2j + 4})
		  + O(1)\lambda_i^{-2j-3} (|x|^{j+2} + |x|^{2j+5})\nonumber\\
		  &\quad
		 + O(1)\lambda_i^{-3j}\eta_{i,j}^3 |x|^2
	  + O(1)\lambda_i^{-3j-3} |x|^{2}
		  \text{ for } |x| \leq \lambda_i/C,
	\label{Eq:RWij+1}
\end{align}
where
\[
\widehat{\tilde R}_i^{(j+1)}
	= O(1) \lambda_i^2 \eta_{i,j}^2  (|x|^2 + |x|^{2j+2})
		+ O(1) (|x|^2 + |x|^{2j+4})
		 \text{ for } |x| \leq \lambda_i/C.
\]

We next consider $A_{\tilde g_i}[W_i^{(\ell)}]$ for $\ell = j, j+1$ and write this as
\begin{equation}
A_{\tilde g_i}[W_i^{(\ell)}] =: 2I + \tilde Z_i^{(\ell)}.
	\label{Eq:tZij}
\end{equation}
Define:
\[
\widehat{\tilde Z}_i^{(\ell)}
	=   W   x_d \partial_d \hat h_i^{(\ell)}
		+ W^2 \mathrm{DA}_\delta(\hat h_i^{(\ell)})
		+ W \nabla^2 \hat z_i^{(\ell)} 
		- 2 x^d \partial_d \hat z_i^{(\ell)} I 
		+ 2\hat z_i^{(\ell)} I, \quad \ell = j, j+1.
\]

\begin{lemma}\label{Lem:ZmCNC}
Assume that \eqref{Eq:hiSize} holds for some $j$ satisfying \eqref{Eq:jn/2}. Let $\hat z_i^{(j)}$ and $\tilde Z_i^{(j)}$ be given by \eqref{Eq:zlEq} and \eqref{Eq:tZij}, respectively. Then, for $|x| \leq \lambda_i/C$, 
\begin{align*}
\tilde Z_i^{(j)}
	&= \lambda_i^{-j} \widehat{\tilde Z}_i^{(j)}
		 + O(1)\lambda_i^{-j-1}W^2 |x|^{j-1} 
		+O(1) \lambda_i^{-2j} \eta_{i,j}^2 
				+ O(1) \lambda_i^{-2j-2}
				 \\
	&= O(1) \lambda_i^{-j} \eta_{i,j} (1 + |x|^{j+2})
		+ O(1) \lambda_i^{-j-1} (1 + |x|^{j+3}),\\
\tr(\tilde Z_i^{(j)}) 
	&= \frac{1}{2(n-1)} \lambda_i^{-2j}\widehat{\tilde R}_i^{(j)}
		+  O(1)\lambda_i^{-2j-1} \eta_{i,j}  (|x|^{j+1} + |x|^{2j+3})
		\nonumber\\
		 &\quad
		 + O(1)\lambda_i^{-2j-2}  (|x|^{j+1} + |x|^{2j+4})
		 + O(1)\lambda_i^{-3j}\eta_{i,j}^3   |x|^2
		 + O(1)\lambda_i^{-3j-3}  |x|^2.
\end{align*}
Moreover, if $j$ satisfies \eqref{Eq:j+1n/2}, then
\begin{align*}
\tilde Z_i^{(j+1)}
	&= \lambda_i^{-j-1} \widehat{\tilde Z}_i^{(j+1)}
		 + O(1)\lambda_i^{-j-2}W^2 |x|^{j} 
		+O(1) \lambda_i^{-2j} \eta_{i,j}^2 
				+ O(1) \lambda_i^{-2j-2}
				 \\
	&= O(1) \lambda_i^{-j} \eta_{i,j} (1 + |x|^{j+2})
		+ O(1) \lambda_i^{-j-1} (1 + |x|^{j+3}),\\
\tr(\tilde Z_i^{(j+1)}) 
	&= \frac{1}{2(n-1)} \lambda_i^{-2j-2}\widehat{\tilde R}_i^{(j+1)}
		   + O(1)\lambda_i^{-2j-2} \eta_{i,j} (|x|^{j+2} + |x|^{2j + 4})
		  \nonumber\\
		  &\quad
		 + O(1)\lambda_i^{-2j-3} (|x|^{j+2} + |x|^{2j+5})
		 + O(1)\lambda_i^{-3j}\eta_{i,j}^3 |x|^2
	  + O(1)\lambda_i^{-3j-3} |x|^{2}.
\end{align*}
\end{lemma}

\begin{proof}
The formulae for $\tr(\tilde Z_i^{(j)})$ and $\tr(\tilde Z_i^{(j+1)})$ follow from \eqref{Eq:RWij}, \eqref{Eq:bRij} and \eqref{Eq:RWij+1}. Next, 
we compute using \eqref{Eq:gd-1}, \eqref{Eq:bz2m}, \eqref{Eq:bq2m}, \eqref{Eq:bz2m+1} and \eqref{Eq:bq2m+1}:
\begin{align*}
(\tilde g_i^{-1/2} A_{\tilde g_i}[W_i^{(j)}] \tilde g_i^{1/2} )_{ab}
	&= (\tilde g_i^{-1/2} A_{\tilde g_i}[W] \tilde g_i^{1/2})_{ab}\\
		&\quad
		+	\lambda_i ^{-j }\Big[W   \partial_a \partial_b \hat z_i^{(j )} 
			- 2 x_d \partial_d \hat z_i^{(j )} \delta_{ab}
			+ 2\hat z_i^{(j )} \delta_{ab}\Big]\\
			&\quad
				+O(1) \lambda_i^{-2j} \eta_{i,j}^2 (1 + |x|^{2j+2}) 
				+ O(1) \lambda_i^{-2j-2}(1 + |x|^{2j+4}),\\
(\tilde g_i^{-1/2} A_{\tilde g_i}[W_i^{(j+1)}] \tilde g_i^{1/2} )_{ab}
	&= (\tilde g_i^{-1/2} A_{\tilde g_i}[W] \tilde g_i^{1/2})_{ab}\\
		&\quad
		+	\lambda_i ^{-j -1}\Big[W   \partial_a \partial_b \hat z_i^{(j +1)} 
			- 2 x_d \partial_d \hat z_i^{(j+1 )} \delta_{ab}
			+ 2\hat z_i^{(j+1 )} \delta_{ab}\Big]\\
			&\quad
				+O(1) \lambda_i^{-2j} \eta_{i,j}^2 (1 + |x|^{2j+2}) 
				+ O(1) \lambda_i^{-2j-2}(1 + |x|^{2j+4}).
\end{align*}
The formulae for $\tilde Z_i^{(j)}$ and $\tilde Z_i^{(j+1)}$ follow from the above and the formula for $Z_i$ in Lemma \ref{Lem:ZCNC}. 
\end{proof}

We need some preparation to compute $f(\lambda(A_{\tilde g_i}[W_i^{(j)}]))$. Define
\begin{equation}
\begin{cases}
\mathcal{V}
	&= \big\{A \in \mathrm{Sym}^{n\times n}: \lambda(A) \in \Gamma\big\},\\
F(A)
	&= f(\lambda(A)), \quad A \in \mathcal{V}.
\end{cases}
\label{Eq:FVDef}
\end{equation}

\begin{lemma}\label{Lem:c1c2}
If $f$ is symmetric, then there exist $c_1, c_2, c_3$ depending only on $f$ such that
\begin{align}
\frac{d}{d}\Big|_{t=0} F(2I + tA) &= c_1 \tr(A),
	\label{Eq:DF(I)}\\
\frac{d^2}{dt^2}\Big|_{t=0} F(2I + tA) &= c_2 |A|^2 + c_3 (\tr(A))^2.
	\label{Eq:D2F(I)}
\end{align}
If, in addition, $f$ satisfies \eqref{f-ellipticity} and \eqref{f-concavity}, then $c_1 > 0$, $c_2 \leq 0$ and $c_2 + nc_3 \leq 0$. If \eqref{f-homogeneity} and \eqref{f-normalization} also hold, then $c_1 = \frac{1}{2n}$ and $c_2 + nc_3 = 0$.
\end{lemma}

\begin{proof}
By the symmetry of $f$, $\nabla f(2, \ldots, 2) = (c_1, \ldots, c_1)$ for some constant $c_1$. Consider the matrix $H = \nabla^2 f(2, \ldots, 2)$. By the symmetry of $f$, all diagonal entries of $H$ are equal, and all non-diagonal entries of $H$ are also equal:
\[
H = \begin{pmatrix} c_2 + c_3 &c_3 &\ldots &c_3\\
c_3 & c_2 + c_3 & \ldots & c_3\\
\vdots & \vdots & \ddots & \vdots\\
c_3 & c_3 & \ldots & c_2 + c_3
\end{pmatrix} \text{ for some constants } c_2, c_3.
\]
In particular,
\begin{equation}
Hx \cdot x = (c_2 + c_3) |x|^2 + 2c_3 \sigma_2(x) = c_2|x|^2 + c_3\sigma_1^2(x) \text{ for all } x \in \RR^n.
	\label{Eq:Hxx}
\end{equation}

Now consider a symmetric matrix $A$ with eigenvalues $x = (x_1, \ldots, x_n)$. We have
\[
F(2I + tA) = f(2 + tx_1, \ldots, 2 + t x_n),
\]
and so
\begin{align*}
\frac{d}{dt}\Big|_{t = 0} F(2I + tA) 
	&= \frac{d}{dt}\Big|_{t = 0}  f(2 + tx_1, \ldots, 2 + t x_n)
	= c_1 \sigma_1(x) = c_1 \tr(A),\\
\frac{d^2}{dt^2}\Big|_{t=0} F(2I + tA) 
	&= \frac{d^2}{dt^2}\Big|_{t=0} f(2 + tx_1, \ldots, 2 + t x_n) = H x \cdot x\\
	& = c_2|x|^2 + c_3\sigma_1^2(x)  = c_2|A|^2 + c_3 (\tr(A))^2.
\end{align*}
This proves \eqref{Eq:DF(I)} and \eqref{Eq:D2F(I)}. 

If $f$ satisfies \eqref{f-ellipticity}, then $c_1 > 0$. If $f$ satisfies \eqref{f-concavity}, then $H$ is negative semi-definite. Taking $x$ with $\sigma_1(x) = 0$ in \eqref{Eq:Hxx} implies $c_2 \leq 0$. Taking $x = (1, \ldots, 1)$ in \eqref{Eq:Hxx} gives $c_2 + nc_3 \leq 0$. In addition, if \eqref{f-homogeneity} and \eqref{f-normalization} hold, then $f(2 + t, \dots, 2 + t) = 1 + \frac{t}{2}$ and so
\begin{align*}
\frac{1}{2} 
	&= \frac{d}{dt}\Big|_{t=0} f(2 + t, \dots, 2 + t) = nc_1,\\
0
	&= \frac{d^2}{dt^2}\Big|_{t=0} f(2 + t, \dots, 2 + t) = nc_2 + n^2 c_3.
\end{align*}
The result follows.
\end{proof}

\begin{lemma}\label{Lem:skW}
Assume that \eqref{Eq:hiSize} holds for some $C_1 > 0$ and $j$ satisfying \eqref{Eq:jn/2}. Let $W_i^{(j)}$ be given by \eqref{Eq:Wmdef} and let $c_1, c_2$ be as in Lemma \ref{Lem:c1c2}. Then, there exists $C$ depending on $n, (f,\Gamma)$, an upper bound for  $\|g_i\|_{C^{2j+5}(\bar B)}$ and $C_1$ such that, for $|x| \leq \frac{1}{C}\lambda_i^{\frac{j}{j+2}}$, we have $\lambda(A_{\tilde g_i}[W_i^{(j)}]) \in \Gamma$ and 
\begin{align}
f(\lambda(A_{\tilde g_i}[W_i^{(j)}]))
	&= 1 +  \lambda_i^{-2j}\Big[\frac{c_1}{2(n-1)} \widehat{\tilde R}_i^{(j)} + \frac{1}{2} c_2|\widehat{\tilde Z}_i^{(j)}|^2\Big]\nonumber\\
		 &\qquad
			+  O(1)\lambda_i^{-2j-1} \eta_{i,j} (|x|^{j-1} + |x|^{2j+5})
		+ O(1)\lambda_i^{-2j-2}(|x|^{j-1} + |x|^{2j+6})
		\nonumber\\
		&\qquad + O(1) \lambda_i^{-3j} \eta_{i,j}^3 (1 + |x|^{3j+6})
		+ O(1) \lambda_i^{-3j-3} .
	\label{Eq:s2W}
\end{align}
Moreover, if $j$ satisfies \eqref{Eq:j+1n/2}, then we also have that
$\lambda(A_{\tilde g_i}[W_i^{(j+1)}]) \in \Gamma$ and 
\begin{align}
f(\lambda(A_{\tilde g_i}[W_i^{(j+1)}]))
	&= 1 +  \lambda_i^{-2j-2}\Big[\frac{c_1}{2(n-1)} \widehat{\tilde R}_i^{(j+1)} + \frac{1}{2} c_2|\widehat{\tilde Z}_i^{(j+1)}|^2\Big]\nonumber\\
		 &\qquad
		+O(1)\lambda_i^{-2j-2} \eta_{i,j} (|x|^{j} + |x|^{2j + 6})
		 + O(1)\lambda_i^{-2j-3} (|x|^{j} + |x|^{2j+7}) \nonumber\\
		  &\qquad
		 + O(1)\lambda_i^{-3j}\eta_{i,j}^3 (1 + |x|^{3j+6})
		  + O(1)\lambda_i^{-3j-3}  .
	\label{Eq:s2W+1}
\end{align}
\end{lemma}

\begin{proof} 
Recall that, by Lemma \ref{Lem:ZmCNC},
\[
|\tilde Z_i^{(j)}|
	=  O(1) \lambda_i^{-j} \eta_{i,j} (1 + |x|^{j+2})
		+ O(1) \lambda_i^{-j-1} (1 + |x|^{j+3}).
\]
By Lemma \ref{Lem:c1c2}, we then have for $|x| \leq \frac{1}{C} \lambda_i^{\frac{j}{j+2}}$ that $\lambda(A_{\tilde g_i}[W_i^{(j)}]) \in \Gamma$ and, hence, by Taylor's theorem,
\begin{align*}
f(\lambda(A_{\tilde g_i}[W_i^{(j)}]))
	&= 1 + c_1 \tr(\tilde Z_i^{(j)}) + \frac{1}{2} c_2|\tilde Z_i^{(j)}|^2 + \frac{1}{2} c_3 (\tr(\tilde Z_i^{(j)}))^2 + O(1) |\tilde Z_i^{(j)}|^3\\
	&= 1 + \lambda_i^{-2j}\Big[\frac{c_1}{2(n-1)} \widehat{\tilde R}_i^{(j)} + \frac{1}{2} c_2|\widehat{\tilde Z}_i^{(j)}|^2\Big] \\
		&\quad
		+ O(1)\Big|\tr(\tilde Z_i^{(j)}) - \frac{\lambda_i^{-2j}}{2(n-1)}  \widehat{\tilde R}_i^{(j)}\Big|
		+ O(1) \lambda_i^{-j}|\widehat{\tilde Z}_i^{(j)}||\tilde Z_i^{(j)} - \lambda_i^{-j} \widehat{\tilde Z}_i^{(j)}|
	\\
		&\quad  + O(1)|\tilde Z_i^{(j)} - \lambda_i^{-j} \widehat{\tilde Z}_i^{(j)}|^2 + O(1) |\tr(\tilde Z_i^{(j)})|^2 + O(1) |\tilde Z_i^{(j)}|^3.
\end{align*}
In view of Lemma \ref{Lem:ZmCNC}, estimate \eqref{Eq:s2W} follows. 

When $j$ satisfies \eqref{Eq:j+1n/2}, then, by Lemma \ref{Lem:ZmCNC},
\[
|\tilde Z_i^{(j+1)}|
	=  O(1) \lambda_i^{-j} \eta_{i,j} (1 + |x|^{j+2})
		+ O(1) \lambda_i^{-j-1} (1 + |x|^{j+3}).
\]
We again have $\lambda(A_{\tilde g_i}[W_i^{(j+1)}]) \in \Gamma$ for $|x| \leq \frac{1}{C} \lambda_i^{\frac{j}{j+2}}$, and, by Taylor's theorem, \eqref{Eq:s2W+1} holds.
\end{proof}

\subsection{Barrier construction}\label{SSec:BC}

We proceed to perturb $W_i^{(j)}$ to an upper barrier for \eqref{Eq:ts2Yi}.
Introducing the notation
\[
\mathcal{A}[\tilde h_i,w] = A_{\tilde g_i} [w],
\]
we can write
\begin{align}
A_{\tilde g_i} [W_i^{(j)} + \psi]
	&= A_{\tilde g_i} [W_i^{(j)}] +  \underbrace{(\mathcal{A}[0,W + \psi] - \mathcal{A}[0,W])}_{=: U[\psi]}   + E_i^{(j)}[\tilde h_i,\psi],\label{Eq:CAthpsiDecomp}\\
E_i^{(j)}[\tilde h_i,\psi]
	&= \int_0^1 \frac{d}{dt} \Big\{\mathcal{A}[t\tilde h_i, W + \psi + t(\lambda_i^{-j}\hat z_i^{(j)} + \lambda_i^{-2j} \hat q_i^{(j)})]\nonumber \\
		&\qquad\qquad- \mathcal{A}[t\tilde h_i,W  + t (\lambda_i^{-j}\hat z_i^{(j)} + \lambda_i^{-2j} \hat q_i^{(j)})]\Big\}\,dt.\nonumber
\end{align}

By direct computation using \eqref{Eq:SchTra}, \eqref{Eq:gd-1} and \eqref{Eq:bz2m} as well as Lemma \ref{Lem:SchoutenExpansion}, we have
\begin{equation}
U[\psi] 
	= W  \nabla^2 \psi 
		+  2 \psi I 
		-   2x \cdot \nabla \psi I
			+ \psi \nabla^2 \psi		
			-  \frac{1}{2} |\nabla \psi|^2  I,
	\label{Eq:Upsidef}
\end{equation}
and 
\begin{align}
E_i^{(j)} [\tilde h_i,\psi]
	&=  O(1)  \lambda_i^{-j} \eta_{i,j} (1  + |x|^{j}) (|x|^2 |\nabla^2 \psi| + |x||\nabla  \psi|  +   |\psi|) \nonumber\\
		&\qquad + O(1)  \lambda_i^{-j-1}  (1  + |x|^{j+1}) (|x|^2 |\nabla^2 \psi| +  |x||\nabla  \psi|  +   |\psi|)\nonumber\\
		&\qquad + O(1)  \lambda_i^{-j} \eta_{i,j} (1  + |x|^{j-2}) (|x|^2 |\nabla^2 \psi| +|x||\nabla  \psi|  +   |\psi|) ^2\nonumber\\
		&\qquad + O(1)  \lambda_i^{-j-1}  (1  + |x|^{j-1}) (|x|^2 |\nabla^2 \psi| + |x||\nabla  \psi|  +   |\psi|)^2 .
		\label{Eq:Ethpsi}
\end{align}
Note that, when $j$ satisfies \eqref{Eq:j+1n/2}, $E_i^{(j+1)} [\tilde h_i,\psi]$ is bounded by the same quantity on the right-hand side of \eqref{Eq:Ethpsi}.

\begin{lemma}\label{Lem:WBarrier1}
Let $\nu \in (0,1]$. Assume that \eqref{Eq:hiSize} holds for some $2 \leq j < \frac{n-2 - 2\nu}{2}$ and $C_1 > 0$. Let $W_i^{(j)}$ be given by \eqref{Eq:Wmdef}.  Then there exists $C_2 > 1$ depending  only on $n$, an upper bound for  $\|g_i\|_{C^{2j+5}(\bar B)}$, $C_1$ and $\nu$ such that, for every $\alpha \geq C_2$,
\[
\sigma_1(A_{\tilde g_i}[W_i^{(j)} + \alpha \lambda_i^{-2j} (\eta_{i,j} + \lambda_i^{-\nu})^2 |x|^{2j+2+2\nu}])
	\leq 2n - \frac{1}{C}\alpha \lambda_i^{-2j} (\eta_{i,j}+  \lambda_i^{-\nu})^2 |x|^{2j+2 + 2\nu}
\]
in 
\[
\Omega_{i,C_2} := \Big\{x: C_2 < |x| < \lambda_i/C_2\Big\}.
\]
\end{lemma}
\begin{proof}
We assume throughout that $\alpha \geq 1$ and $1 \leq |x| \leq \lambda_i$. Throughout the proof, the $O(1)$ terms and the constants $C$ depend only on $n$, an upper bound for  $\|g_i\|_{C^{2j+5}(\bar B)}$, $C_1$ and $\nu$. They are independent of $\alpha$ and $\lambda_i$.

Let $\phi = \lambda_i^{-2j} (\eta_{i,j}+  \lambda_i^{-\nu})^2 |x|^{2j+2 + 2\nu}$. Taking the trace of \eqref{Eq:CAthpsiDecomp} and then using \eqref{Eq:RWij}, \eqref{Eq:bRij}, \eqref{Eq:Upsidef} and \eqref{Eq:Ethpsi}, we get
\begin{align*}
\sigma_1(A_{\tilde g_i}[W_i^{(j)} + \alpha \phi  ])
	&= 2n
		+  \alpha W (\phi'' + \frac{n-1}{r} \phi') + 2n\alpha \phi
		- 2n\alpha r \phi'\\
		&\qquad 
			+ \alpha^2 \phi(\phi'' + \frac{n-1}{r} \phi') - \frac{n\alpha^2 }{2} (\phi')^2\\
		&\qquad
		 + O(1)  \phi
		 + O(1)  \lambda_i^{-j}  |x|^{j} \alpha \phi (1 + \alpha |x|^{-2} \phi).
\end{align*}
A direct computation shows that, provided $|x| \geq C_2$ with $C_2$ sufficiently large,
\begin{align}
W (\phi'' + \frac{n-1}{r} \phi') + 2n \phi
		- 2n r \phi' 
		&\leq - \frac{1}{C} \phi,\nonumber\\
\phi(\phi'' + \frac{n-1}{r} \phi') - \frac{n}{2} (\phi')^2 
	&\leq -\frac{1}{C} |x|^{-2} \phi^2.
	\label{Eq:phi2}
\end{align}
Therefore, after increasing $C_2$ if necessary, we have for $\alpha \geq C_2$ and $x \in \Omega_{i,C_2}$ that
\begin{align*}
 \sigma_1(A_{\tilde g_i}[W_i^{(j)} + \alpha \phi])
	&\leq 2n - \frac{\alpha}{C}\phi
		-  \frac{\alpha^2}{C} |x|^{-2} \phi^2,
\end{align*}
which completes the proof.
\end{proof}

\begin{lemma}\label{Lem:WBarrier3}
Let $n = 6$ and let $W_i^{(2)}$ be given by \eqref{Eq:Wmdef}.  Then there exists $C_2 > 1$ depending  only on an upper bound for  $\|g_i\|_{C^{9}(\bar B)}$ such that, for every $\alpha \geq C_2$,
\[
\sigma_1\Big(A_{\tilde g_i}\big[W_i^{(2)} + \alpha \lambda_i^{-4}(2|x|^6 + 40 |x|^4 - \lambda_i^{-1} |x|^7)\big]\Big)
	\leq 2n - \frac{1}{C} \alpha \lambda_i^{-5} |x|^7.
\]
in $\Omega_{i,C_2} = \big\{x: C_2 < |x| < \frac{1}{C_2} \lambda_i\big\}$.
\end{lemma}
\begin{proof}
We assume throughout that $\alpha \geq 1$ and $1 \leq |x| \leq \lambda_i$. Throughout the proof, the $O(1)$ terms and the constants $C$ depend only on an upper bound for  $\|g_i\|_{C^{9}(\bar B)}$. They are independent of $\alpha$ and $\lambda_i$.

We note that, thanks to Remark \ref{Rem:div2h}, the correction term $\hat z_i^{(2)}$ satisfies an estimate better than \eqref{Eq:bz2m}:
\[
|x|^2|\nabla^2 \hat z_i^{(2)}(x)|  
	+|x| |\nabla \hat z_i^{(2)}(x)|  + |\hat z_i^{(2)}(x)| 
	\leq O(1) \lambda_i^{-2}  |x|^{6} \text{ for } 1 \leq |x| \leq \lambda_i.
\]
Therefore, by \eqref{Eq:bRij} and Remark \ref{Rem:QRh},
\[
\widehat{\tilde R}_i^{(2)}
	\leq  O(1) \lambda_i^{-1} |x|^7	 \text{ for } 1 \leq |x| \leq \lambda_i/C.
\]
Using this in \eqref{Eq:RWij} gives
\begin{equation}
R_{(W_i^{(2)})^{-2}\tilde g_i}
	\leq 4n(n-1) 
	+ O(1) \lambda_i^{-5} |x|^7 \text{ for } 1 \leq |x| \leq \lambda_i/C.
	\label{Eq:RWij2}
\end{equation}

Let $\phi = 2\lambda_i^{-4}|x|^6 + 40 \lambda_i^{-4} |x|^4 - \lambda_i^{-5} |x|^7$. Note that $\phi \geq 0$ for $|x| \leq \lambda_i$. Taking the trace of \eqref{Eq:CAthpsiDecomp} and then using \eqref{Eq:RWij2}, \eqref{Eq:Upsidef} and \eqref{Eq:Ethpsi}, we get
\begin{align}
\sigma_1(A_{\tilde g_i}[W_i^{(2)} + \alpha \phi ])
	&\leq 2n
		+ O(1) \lambda_i^{-5} |x|^7
		+ \alpha W ( \phi'' + \frac{n-1}{r}  \phi' ) + 2n\alpha\phi
		- 2n \alpha r \phi'\nonumber\\
		&\qquad 
			+  \alpha^2 \phi(\phi'' + \frac{n-1}{r} \phi') - \frac{n\alpha^2 }{2} (\phi')^2\nonumber\\
		&\qquad
		 + O(1)  \alpha\lambda_i^{-2}  |x|^{2}  \phi (1 +  \alpha|x|^{-2} \phi).
		 \label{Eq:n6B-1}
\end{align}
On the other hand, provided $|x| \geq C_2$ with $C_2$ sufficiently large, a computation shows that 
\begin{equation}
W (\phi'' + \frac{n-1}{r} \phi') + 2n \phi
		- 2n r \phi' 
		\leq -\frac{1}{C} \lambda_i^{-4}|x|^4 - \frac{1}{C} \lambda_i^{-5} |x|^7.
		\label{Eq:n6B-2}
\end{equation}
In particular, after increasing $C_2$ if necessary, we have for $\alpha \geq C_2$ that the error terms $O(1) \lambda_i^{-5}|x|^7$ and $O(1) \alpha \lambda_i^{-2}|x|^2 \phi$ in \eqref{Eq:n6B-1} can be absorbed by $\frac{\alpha}{2}$ times the right-hand side of \eqref{Eq:n6B-2}. Moreover, increasing $C_2$ if necessary, \eqref{Eq:phi2} remains valid in $\Omega_{i,C_2}$. Thus, after possibly enlarging $C_2$, we have for $\alpha \geq C_2$ and $C_2 < |x| < \frac{1}{C_2} \lambda_i$ that
\begin{align*}
 \sigma_1(A_{\tilde g_i}[W_i^{(2)} + \alpha\phi])
	&\leq 2n - \frac{1}{C}\alpha \lambda_i^{-5} |x|^7 -  \frac{1}{C} \alpha^2 |x|^{-2} \phi^2,
\end{align*}
which completes the proof.
\end{proof}

\begin{lemma}\label{Lem:WBarrier4}
Let $n = 8$ and let $W_i^{(3)}$ be given by \eqref{Eq:Wmdef}. Then there exists $C_2 > 1$ depending  only on an upper bound for  $\|g_i\|_{C^{9}(\bar B)}$such that, for every $\alpha \geq C_2$,
\begin{multline*}
\sigma_1\Big(A_{\tilde g_i}\big[W_i^{(3)} + \alpha \lambda_i^{-4}((\eta_{i,2} + \lambda_i^{-1})^2 |x|^7 + 2\lambda_i^{-2}|x|^8 + 30\lambda_i^{-2}|x|^6  - \lambda_i^{-3} |x|^9 )\big]\Big)\\
	\leq 2n
	 - \frac{1}{C}\alpha \lambda_i^{-4}(\eta_{i,2} + \lambda_i^{-1})^2 |x|^7.
\end{multline*}
in $\Omega_{i,C_2} = \big\{x: C_2 < |x| < \lambda_i/C_2\big\}$.
\end{lemma}

\begin{proof}
We assume throughout that $\alpha \geq 1$ and $1 \leq |x| \leq \lambda_i$. In the proof, the $O(1)$ terms and the constants $C$ depend only on an upper bound for $\|g_i\|_{C^{9}(\bar B)}$. They are independent of $\alpha$ and $\lambda_i$.

We note that, thanks to Remark \ref{Rem:div2h}, the correction term $\hat z_i^{(3)}$ satisfies an estimate better than \eqref{Eq:bz2m}:
\[
|x|^2|\nabla^2 \hat z_i^{(3)}(x)|  
	+|x| |\nabla \hat z_i^{(3)}(x)|  + |\hat z_i^{(3)}(x)| 
	\leq O(1) \lambda_i^{-1}  |x|^{6} \text{ for } 1 \leq |x| \leq \lambda_i.
\]
Therefore, by \eqref{Eq:bRij} and Remark \ref{Rem:QRh},
\[
\widehat{\tilde R}_i^{(3)}
	\leq 
	 O(1) \lambda_i  \eta_{i,2} |x|^7	
		+ O(1) \lambda_i^{-2} |x|^{10} \text{ for } 1 \leq |x| \leq \lambda_i/C.
\]
Using this in \eqref{Eq:RWij+1} gives
\begin{equation}
R_{(W_i^{(3)})^{-2}\tilde g_i}
	\leq 4n(n-1) 
			+ O(1) \lambda_i^{-5}\eta_{i,2}|x|^7
		  + O(1)\lambda_i^{-7}  |x|^{9}
	  	 \text{ for } 1 \leq |x| \leq \lambda_i/C.
	\label{Eq:RWij3}
\end{equation}

Let $\phi = \lambda_i^{-4}((\eta_{i,2} + \lambda_i^{-1})^2 |x|^7 + 2\lambda_i^{-2}|x|^8 + 30\lambda_i^{-2}|x|^6  - \lambda_i^{-3} |x|^9 )$. Note that $\phi \geq 0$ for $ |x| \leq \lambda_i$.
Taking the trace of \eqref{Eq:CAthpsiDecomp} and then using \eqref{Eq:RWij3}, \eqref{Eq:Upsidef} and \eqref{Eq:Ethpsi}, we get
\begin{align}
\sigma_1(A_{\tilde g_i}[W_i^{(3)} + \alpha \phi ])
	&\leq 2n
				+ O(1) \lambda_i^{-5}\eta_{i,2}|x|^7
		+ O(1)\lambda_i^{-7}  |x|^{9}
		\nonumber
		\\
		&\qquad
		+  \alpha W ( \phi'' + \frac{n-1}{r}  \phi' ) + 2n\alpha\phi
		- 2n\alpha r \phi'\nonumber\\
		&\qquad 
			+  \alpha^2 \phi(\phi'' + \frac{n-1}{r} \phi') - \frac{n\alpha^2 }{2} (\phi')^2\nonumber\\
		&\qquad
		 + O(1) \alpha \lambda_i^{-2}  |x|^{2}  \phi (1 +  \alpha |x|^{-2} \phi).
	\label{Eq:n8B-1}
\end{align}
On the other hand, provided $|x| \geq C_2$ with $C_2$ sufficiently large, a computation shows that
\begin{equation}
W (\phi'' + \frac{n-1}{r} \phi') + 2n \phi
		- 2n r \phi' 
		\leq  - \frac{1}{C} \lambda_i^{-4}(\eta_{i,2} + \lambda_i^{-1})^2 |x|^7 - \frac{1}{C} \lambda_i^{-6}|x|^6
		 - \frac{1}{C} \lambda_i^{-7} |x|^9.
	\label{Eq:n8B-2}
\end{equation}
In particular, after increasing $C_2$ if necessary, we have for $\alpha \geq C_2$ that the error terms $O(1) \lambda_i^{-5}\eta_{i,2}|x|^7$, $O(1)\lambda_i^{-7}  |x|^{9}$ and $O(1) \alpha \lambda_i^{-2}|x|^2 \phi$ in \eqref{Eq:n8B-1} can be absorbed by $\frac{\alpha}{2}$ times the right-hand side of \eqref{Eq:n8B-2}. Furthermore, after possibly enlarging $C_2$, the estimate \eqref{Eq:phi2} holds for $x \in \Omega_{i,C_2}$. Therefore, we have for $\alpha \geq C_2$ and $x \in\Omega_{i,C_2}$ that
\begin{align*}
 \sigma_1(A_{\tilde g_i}[W_i^{(3)} + \alpha\phi])
	&\leq 2n  - \frac{1}{C}\alpha \lambda_i^{-4}(\eta_{i,2} + \lambda_i^{-1})^2 |x|^7
	- \frac{1}{C} \alpha^2 |x|^{-2} \phi^2,
\end{align*}
yielding the desired inequality.
\end{proof}

\section{Rate of convergence}\label{Sec:UB}

We now prove Proposition \ref{Prop:RateXj} on the $C^0$ rate of convergence of $\tilde w_i$.  Recall that, by Liouville-type theorems (see \cite[Theorem 1.3]{LiLi05}), gradient estimates, Hessian estimates (see \cite{Chen05, GW03-IMRN}, \cite[Theorem 1.10]{Li09-CPAM}, \cite[Theorem 1.20]{LiLi03}, \cite{Wang06}) and the Evans--Krylov theorem, there exists $\hat r_i \rightarrow \infty$ such that
\begin{equation}
\|\tilde w_i - W\|_{C^2(\bar B_{\hat r_i}(0))} \rightarrow 0.
	\label{Eq:twiLiouville}
\end{equation}

We start with a lemma which gives a coarse upper bound for $\tilde w_i$.

\begin{lemma}\label{Lem:twiUB}
Let $n \geq 3$ and $\{g_i\}$ be a sequence of Riemannian metrics on the closed unit ball $\bar B \subset \RR^n$ which converges smoothly to some smooth metric $g_\infty$ on $\bar B$. Suppose that $w_i \in C^\infty(\bar B)$ satisfies \eqref{Eq:s2Yi} and \eqref{Eq:wiBl} for some $C_0 > 0$ and let $\tilde w_i$ and $\tilde g_i$ be defined by \eqref{Eq:twiDef} and \eqref{Eq:tgiDef}.  Then, for every $\vareps > 0$, there exists a constant $C$ depending only on $n$, $(f,\Gamma)$, $C_0$, $\vareps$ and an upper bound for $\|g_i\|_{C^6(\bar B)}$ such that
\[
\tilde w_i \leq (1 + \vareps)W  \text{ in }  B_{\lambda_i/C} \text{ for large } i.
\]
\end{lemma}

It is more convenient to work with
\[
\tilde u_i = \tilde w_i^{-\frac{n-2}{2}}.
\]
Observe that, by the homogeneity and the symmetry of $f$ and the normalization \eqref{f-normalization}, $\nabla f(2, \ldots, 2) = (\frac{1}{2n}, \ldots, \frac{1}{2n})$ (see the proof of Lemma \ref{Lem:c1c2}). Thus, by \eqref{f-concavity},
\[
f(\lambda) \leq f(2, \ldots, 2) + \nabla f(2, \ldots, 2) \cdot (\lambda_1 - 2, \ldots, \lambda_n - 2) = \frac{1}{2n} \sigma_1(\lambda) \text{ for all } \lambda \in \Gamma.
\]
Consequently, \eqref{Eq:ts2Yi} implies that $\sigma_1(A_{\tilde g_i}[\tilde w_i]) \geq 2n$, i.e. 
\begin{equation}
-L_{\tilde g_i} \tilde u_i := -\Delta_{\tilde g_i} \tilde u_i + \frac{n-2}{4(n-1)} R_{\tilde g_i} \tilde u_i \geq  n(n-2)\tilde u_i^{\frac{n+2}{n-2}} \text{ in } B_{\lambda_i}.
	\label{Eq:s1tui}
\end{equation}

\begin{proof} Fix some small $\vareps > 0$. Fix some small $r_0 > 0$ such that the first eigenvalue of $-L_{g_i}$ in $B_{r_0}$ is positive. In the sequel, $C$ will denote a constant depending only on $n$, $C_0$, $\vareps$, $r_0$ and an upper bound for $\|g_i\|_{C^2(\bar B)}$.

Let $G_i$ denote the Green's function of $-L_{g_i}$ in $B_{r_0}$ with pole at the origin. We have for some large $C$ that
\[
\frac{1 - \vareps}{(n-2)|\SSphere^{n-1}|} |x|^{-(n-2)} \leq G_i(x) \leq \frac{1 + \vareps}{(n-2)|\SSphere^{n-1}|} |x|^{-(n-2)} \text{ in } B_{r_0/C}.
\]

Let
\[
\tilde G_i(x) = (n-2)|\SSphere^{n-1}| \lambda_i^{-(n-2)} G_i(x/\lambda_i).
\]
Then
\[
(1 - \vareps) |x|^{-(n-2)} \leq \tilde G_i(x) \leq (1 +  \vareps) |x|^{-(n-2)} \text{ in } B_{\lambda_i/C}.
\]

Let $R_1$ be large enough such that
\[
(1 - \vareps) \tilde G_i(x) \leq W(x)^{-\frac{n-2}{2}} \leq (1 + \vareps)\tilde G_i(x)  \text{ for } R_1 \leq |x| \leq \lambda_i/R_1.
\]
By \eqref{Eq:twiLiouville} we have for large enough $i$ that 
\begin{equation}
\tilde u_i \geq (1 - \vareps)W^{-\frac{n-2}{2}} \text{ in } \{|x| \leq R_1\}.
	\label{Eq:InnerB}
\end{equation}
By \eqref{Eq:s1tui},
\[
-L_{\tilde g_i} \tilde u_i > 0 \text{ in }B_{\lambda_i}.
\]
Fix some $0 < \delta < n-2$ and $C_\delta \gg R_1$ such that
\[
-L_{\tilde g_i} |x|^{-\delta} \geq \frac{\delta(-\delta + n - 2)}{C} |x|^{-\delta - 2} - C \lambda_i^{-2} |x|^{-\delta} \geq 0 \text{ in } B_{\lambda_i/C_\delta}.
\]
Thus, by the maximum principle, 
\[
\tilde u_i(x) \geq a_i(\tilde G_i(x) - b_i |x|^{-\delta}) \text{ in } R_1 \leq |x| \leq \lambda_i/C_\delta,
\]
where
\[
a_i  = \inf_{|x| = R_1} \frac{\tilde u_i}{\tilde G_i} \geq (1 - \vareps)^2 \text{ and } b_i = \sup_{|x| = \lambda_i/C_\delta} \tilde G_i(x) |x|^\delta \leq (1+\vareps) C_\delta^{n-2 - \delta} \lambda_i^{-(n-2) + \delta}.
\]
Thus, after selecting $C$ sufficiently large, we have
\[
\tilde u_i \geq (1 - \vareps)^3 W^{-\frac{n-2}{2}} \text{ in } R_1 \leq |x| \leq \lambda_i/C.
\]
Recalling \eqref{Eq:InnerB} and returning to $\tilde w_i$, we get the conclusion after a harmless relabelling of $\vareps$.
\end{proof}

\begin{proof}[Proof of Proposition \ref{Prop:RateXj}]
\underline{Step 1:} Let us start with the proof of \eqref{Eq:RateUpj}. Let $C_2 > 1$ be as in Lemma \ref{Lem:WBarrier1}. 
Let
\[
m_i^+ = \frac{1}{\lambda_i^{-2j} (\eta_{i,j} + \lambda_i^{-\nu})^2} \sup_{|x| \leq C_2} (\tilde w_i(x) - W_i^{(j)}(x)),
\]
and select $x_i$ with $|x_i| \leq C_2$ such that $\tilde w_i(x_i) - W_i^{(j)}(x_i) = m_i^+ \lambda_i^{-2j} (\eta_{i,j} + \lambda_i^{-\nu})^2$. Note that $m_i^+ \geq 0$ since $\tilde w_i(0) = W_i^{(j)}(0) = 1$.

By Lemma \ref{Lem:twiUB}, \eqref{Eq:bz2m} and  \eqref{Eq:bq2m}, there exists $C_3 \geq C_2$ such that, for all large $i$,
\[
\tilde w_i \leq \frac{3}{2}W \text{ and } \lambda_i^{-j} |\hat z_i^{(j)}(x)| + \lambda_i^{-2j} |\hat q_i^{(j)}(x)| \leq \frac{1}{2} W \text{ in } \{|x| \leq \frac{1}{C_3} \lambda_i\}.
\]
Hence
\begin{equation}
\tilde w_i \leq 3W_i^{(j)} \text{ in } \{|x| \leq \frac{1}{C_3} \lambda_i\}.
	\label{Eq:R1}
\end{equation}

\medskip
\noindent\underline{Claim:} Let $A_i = \{C_2 \leq |x| \leq \frac{1}{C_3} \lambda_i\}$ and $\bar \phi_i = \lambda_i^{-2j} (\eta_{i,j} + \lambda_i^{-\nu})^2|x|^{2j+2+2\nu}$. Then it holds for all large $i$ that
\[
\tilde w_i \leq W_i^{(j)} + \underline{\alpha}_i^+ \bar \phi_i \quad  \text{ in } A_i,
\]
where $\underline{\alpha}_i^+ = \max\{C_2, m_i^+ C_2^{-2j-2-2\nu}, 6C_3^{2j+2\nu}\}$.

First, we have for $\alpha \geq 6C_3^{2j+2\nu}$ that
\[
\alpha \lambda_i^{-2j-2\nu} |x|^{2j+2+2\nu} \geq 6|x|^2 > 3 W \geq 2 W_i^{(j)} \text{ on } \{|x| = \frac{1}{C_3} \lambda_i\},
\]
and so
\[
W_i^{(j)} + \alpha \bar \phi_i    > 3W_i^{(j)} \stackrel{\eqref{Eq:R1}}{\geq} \tilde w_i  \text{ on } \{|x| = \frac{1}{C_3} \lambda_i \}.
\]
Next, it is clear by the definition of $m_i^+$ that, for $\alpha \geq m_i^+C_2^{-2j-2-2\nu}$,
\[
W_i^{(j)} + \alpha \bar \phi_i  \geq W_i^{(j)} + m_i^+\lambda_i^{-2j} (\eta_{i,j} + \lambda_i^{-\nu})^2\geq \tilde w_i  \text{ on } \{|x| = C_2\}.
\]
We thus have 
\[
\tilde w_i \leq W_i^{(j)} + \alpha \bar \phi_i   \text{ on } \partial A_i \text{ for all } \alpha \geq \underline{\alpha}_i^+.
\]
Now if the claim does not hold, then there exists $\alpha_i > \underline{\alpha}_i^+$ and $y_i$ in the interior of $A_i$ such that
\begin{align*}
\tilde w_i &\leq W_i^{(j)} + \alpha_i \bar \phi_i \text{ in } A_i,\\
\tilde w_i(y_i) &= W_i^{(j)}(y_i) +  \alpha_i \bar \phi_i(y_i) .
\end{align*}
This implies that
\[
2n \leq \sigma_1( A_{\tilde g_i}[\tilde w_i])\big|_{x = y_i}
 \leq \sigma_1( A_{\tilde g_i}[W_i^{(j)}+ \alpha_i \bar  \phi_i  ])\big|_{x = y_i},
\]
which is impossible in view of Lemma \ref{Lem:WBarrier1}. This proves the claim.

In view of the claim, to prove \eqref{Eq:RateUpj}, we only need to show that $m_i^+ $ is bounded from above. Suppose by contradiction that, after passing to a subsequence, $m_i^+  \rightarrow \infty$. Let 
\[
\psi_i^{(j)} = \tilde w_i - W_i^{(j)} .
\]
Then, by the claim as well as the very definition of $m_i^+$,
\begin{equation}
 \psi_i^{(j)} < m_i^+ \lambda_i^{-2j} (\eta_{i,j} + \lambda_i^{-\nu})^2 (1+|x|^{2j+2+2\nu}) \text{ for } |x| \leq \frac{1}{C_3} \lambda_i.
	\label{Eq:R2Up}
\end{equation}
By Liouville-type theorems (see, e.g., \cite[Theorem 1.3]{LiLi05}), gradient estimates, Hessian estimates (see \cite{Chen05, GW03-IMRN}, \cite[Theorem 1.10]{Li09-CPAM}, \cite[Theorem 1.20]{LiLi03}, \cite{Wang06}) and the Evans--Krylov theorem, after passing to a subsequence if necessary, there exists $\hat r_i \rightarrow \infty$ with $\hat r_i \lambda_i^{-\frac{1}{3}} \rightarrow 0$ such that
\begin{equation}
\hat r_i^2 |\nabla^2 \psi_i^{(j)}| + \hat r_i |\nabla \psi_i^{(j)}| + |\psi_i^{(j)}|  = O(\hat r_i^{-2}).
	\label{Eq:o1Pert}
\end{equation}
Recall from Lemma \ref{Lem:ZmCNC} and \eqref{Eq:CAthpsiDecomp} that 
\[
A_{\tilde g_i}[W_i^{(j)}] = 2I +   \tilde Z_i^{(j)}  \text{ and } A_{\tilde g_i}[\tilde w_i] = 2I +  \tilde Z_i^{(j)}  + U[\psi_i^{(j)}] + E_i[\psi_i^{(j)}],
\]
where, by the fact that $\hat r_i \lambda_i^{-\frac{1}{3}} \rightarrow 0$ and $\tilde Z_i^{(j)} = O(1) \lambda_i^{-j} (1+|x|)^{j+2}$,
\[
\|\tilde Z_i^{(j)} \|_{C^0(B_{\hat r_i})} \rightarrow 0,
\]
and, by \eqref{Eq:Upsidef}, \eqref{Eq:Ethpsi} and \eqref{Eq:o1Pert},
\begin{align*}
U[\psi_i^{(j)}]
	&=  W\nabla^2 \psi_i^{(j)} + 2 \psi_i^{(j)} I - 2 x \cdot \nabla \psi_i^{(j)} I + \psi_i^{(j)}\nabla^2 \psi_i^{(j)} - \frac{1}{2} |\nabla \psi_i^{(j)}|^2 I = O(\hat r_i^{-2}),\\
E_i[\psi_i^{(j)}]
	&= o(1)  |\nabla^2 \psi_i^{(j)}| + o(1)  | \nabla \psi_i^{(j)}| + o(1) |\psi_i^{(j)}| = O(\hat r_i^{-2}),
\end{align*}
where here and below $o(1)$ denotes a term such that $\|o(1)\|_{C^0(\bar B_{\hat r_i})} \rightarrow 0$. 
Hence, recalling the function $F$ defined by \eqref{Eq:FVDef}, we have by Lemma \ref{Lem:c1c2} that
\begin{align}
&f(\lambda(A_{\tilde g_i}[\tilde w_i])) - f(\lambda(A_{\tilde g_i}[W_i^{(j)}]))\nonumber\\
	&\quad = F(2I + \tilde Z_i^{(j)} + U[\psi_i^{(j)}] + E_i[\psi_i^{(j)}]) - F(2I + \tilde Z_i^{(j)})\nonumber\\
	&\quad = \nabla F(2I): (U[\psi_i^{(j)}] + E_i[\psi_i^{(j)}]) 
		+ O(1) |\tilde Z_i^{(j)}| |U[\psi_i^{(j)}] + E_i[\psi_i^{(j)}]|\nonumber\\
		&\qquad
		+ O(1)|U[\psi_i^{(j)}] + E_i[\psi_i^{(j)}]|^2\nonumber\\
	&\quad =  c_1\Big[  (1 + |x|^2)(\delta_{ac} + o(1)) \partial_a \partial_c \psi_i^{(j)}
			- 2n (x_d + o(1) ) \partial_d \psi_i^{(j)}  + (2n + o(1)) \psi_i^{(j)}\Big]\nonumber\\	
	&\quad =: c_1 L_i\psi_i^{(j)}.
	\label{Eq:Lw1p}
\end{align}
By \eqref{Eq:s2W}, we have that $\psi_i^{(j)}$ satisfies
\begin{equation}
L_i\psi_i^{(j)} = f_{i}^{(j)} \text{ in } B_{\hat r_i}
	\label{Eq:Lw1}
\end{equation}
where
\[
|f_{ i}^{(j)}|  \leq O(1) \lambda_i^{-2j} \eta_{i,j}^2 (1 + |x|^{2j+4}) + O(1)\lambda_i^{-2j-2\nu} (1+|x|^{2j+4+2\nu}).
\]

Let 
\[
\chi_i^{(j)} =  |x|^{2j+2 +2\nu} + 1 - \frac{1}{m_i^+ \lambda_i^{-2j} (\eta_{i,j} + \lambda_i^{-\nu})^2 } \psi_i^{(j)}.
\]
Then $\chi_i^{(j)} > 0$ in $\{|x| \leq \frac{1}{C_2} \lambda_i^{\frac{1}{3}}\}$ (by \eqref{Eq:R2Up}), and $\chi_i^{(j)}$ satisfies (by \eqref{Eq:Lw1})
\begin{align*}
L_i \chi_i^{(j)} &= g_i^{(j)} \text{ in } \{|x| \leq \hat r_i\},\\
|g_i^{(j)}| &\leq O(1)(1 + |x|^{2j+4+2\nu} ).
\end{align*}
Noting that $\chi_i(0) = 1$, we may apply Harnack's estimate and $W^{2,p}$ estimates (for elliptic equations in non-divergence form), to see that for every $R > 0$, there is a constant $C$ independent of $i$ such that
\[
\|\chi_i^{(j)}\|_{W^{2,p}(B_R)} \leq C(R).
\]
Therefore, after passing to a subsequence, $\chi_i$ converges in $C^{1,\alpha}_{\rm loc}(\RR^n)$. In particular, $\frac{\psi_i^{(j)}}{m_i^+\lambda_i^{-2j} (\eta_{i,j} + \lambda_i^{-\nu})^2 } = |x|^{2j+2+2\nu} + 1 - \chi_i^{(j)}$ converges in $C^{1,\alpha}_{\rm loc}(\RR^n)$ to some function $w_*$ and $x_i$ converges to some $x_*$ such that
\begin{align*}
&L_* w_* =  W \Delta w_*   -  2n x \cdot \nabla w_* + 2n w_*  = 0 \text{ on } \RR^n,\\
& w_*(x)  \leq  |x| ^{2j+2+2\nu} + 1,  w_*(x_*)  \neq 0, w_*(0) = 0, \nabla w_*(0) = 0.
\end{align*}
By a B\^ocher-type result (see, e.g., Lemma \ref{Lem:LBocher}), we have
\[
\begin{cases}
w_*(x) = c_*|x|^n + o(1) |x|^n,\\
\nabla w_*(x) = n c_*|x|^{n-2} x + o(1) |x|^{n-1}
\end{cases}  \text{ as } |x| \rightarrow \infty.
\]
Now, using $L_*(|x|^2 - 1) = 0$ and integration by parts, we get
\begin{align*}
0 
	&= \int_{B_R} [ (|x|^2 - 1) L_* w_* - w_* L_*(|x|^2 - 1) ]  W^{-n-1}\,dx\\
	&=  \int_{\partial B_R} [\partial_r w_* (|x|^2 - 1) - w_* \partial_r (|x|^2 - 1)]W^{-n}\,dS\\
	&= |\mathbb{S}^{n-1}|  (n-2)  c_*+ o(1) \text{ as } R \rightarrow \infty.
\end{align*}
Hence $c_* = 0$, i.e. $w_*(x) = o(1) |x|^n$ as $|x| \rightarrow \infty$. Such a non-trivial solution $w_*$ of $L_*w_* = 0$ on $\RR^n$, satisfying $w_*(0) = 0$ and $\nabla w_*(0) = 0$, cannot exist (see, e.g., \cite[Lemma 2.4]{ChenLin98-JDG}, applied to the function $ W^{-\frac{n}{2}}w_*$). We conclude that \eqref{Eq:RateUpj} holds.

\medskip
\noindent\underline{Step 2:} We now turn to the proof of \eqref{Eq:RateLowj}. Let $C_4$ denote twice the constant $C$ in \eqref{Eq:RateUpj}. Let
\[
\tilde\chi_i^{(j)} = |x|^{2j+2 + 2\nu} + 1 - \frac{1}{C_4 \lambda_i^{-2j} (\eta_{i,j} + \lambda_i^{-\nu})^2} \psi_i^{(j)}.
\]
Then $\tilde\chi_i^{(j)} > 0$ in $\{|x| \leq \frac{1}{C_4} \lambda_i \}$ (by \eqref{Eq:RateUpj}), and $\tilde\chi_i$ satisfies (by \eqref{Eq:Lw1})
\begin{align*}
 L_i  \tilde\chi_i^{(j)} 
			&=  h_i^{(j)} \text{ in } \{|x| \leq \hat r_i\},\\
	|h_i^{(j)}| & \leq O(1)  (1 + |x|^{2j+4+2\nu}).
\end{align*}
Noting that $\tilde\chi_i(0) = 1$, we may apply Harnack's estimate to see that, for every $R > 0$, there is a constant $C$ independent of $i$ such that
\[
\sup_{B_R} \tilde \chi_i \leq C(R).
\]
Estimate \eqref{Eq:RateLowj} follows.
\end{proof}

For $n = 6$, $j = 2$, we have:

\begin{proposition}\label{Prop:RateXj2}
Let $n = 6$ and $\{g_i\}$ be a sequence of Riemannian metrics on the closed unit ball $\bar B \subset \RR^n$ which converges smoothly to some smooth metric $g_\infty$ on $\bar B$. Let $W_i^{(2)}$ be given by \eqref{Eq:Wmdef} in Subsection \ref{SSec:WLC}. Suppose that $w_i \in C^\infty(\bar B)$ satisfies \eqref{Eq:s2Yi} and \eqref{Eq:wiBl} for some $C_0 > 0$ and let $\tilde w_i$ and $\tilde g_i$ be defined by \eqref{Eq:twiDef} and \eqref{Eq:tgiDef}.  Then there exists a constant $C$ depending only on $(f,\Gamma)$, an upper bound for $\|g_i\|_{C^{9}(\bar B)}$ and $C_0$ such that the following estimate holds for all sufficiently large $i$:
\[
\tilde w_i(x) -  W_i^{(2)}(x)  \leq C\lambda_i^{-4}  (1 + |x|^6) \text{ for }  |x| \leq \frac{1}{C} \lambda_i.
\]
Moreover, there exist $\hat r_i \rightarrow \infty$ and a positive non-decreasing function $\Psi: [0,\infty) \rightarrow (0,\infty)$ depending only on $n$ such that
\[
\tilde w_i(x) -   W_i^{(2)} (x)  \geq - C\lambda_i^{-4} \Psi(|x|) \text{ for }  |x| \leq \hat r_i.
\]
\end{proposition}

\begin{proof} We adapt the proof of Proposition \ref{Prop:RateXj} using Lemma \ref{Lem:WBarrier3} instead of Lemma \ref{Lem:WBarrier1}. Let $C_2$ be given by Lemma \ref{Lem:WBarrier3} and define $m_i^+ = \frac{1}{\lambda_i^{-4}} \sup_{|x| \leq C_2} (\tilde w_i(x) - W_i^{(2)}(x))$. One then uses Lemma \ref{Lem:WBarrier3} to show that
\[
\tilde w_i \leq W_i^{(2)} + \underline{\alpha}_i^+ \bar \phi_i \quad  \text{ in } A_i = \{C_2 \leq |x| \leq \frac{1}{C_3}\lambda_i\},
\]
where 
\begin{align*}
\bar \phi_i 	
	&= \lambda_i^{-4}(2|x|^6 + 40  |x|^4 -  \lambda_i^{-1} |x|^7 ),\\
\underline{\alpha}_i^+ 
	&= \max\{C_2, m_i^+ C_2^{-6}, 6C_3^{4}\}.
\end{align*}
The rest of the proof is essentially the same. We skip the details.
\end{proof}

For $n = 8$ and $j = 2$, we have:

\begin{proposition}\label{Prop:RateXj2n8}
Let $n = 8$ and $\{g_i\}$ be a sequence of Riemannian metrics on the closed unit ball $\bar B \subset \RR^n$ which converges smoothly to some smooth metric $g_\infty$ on $\bar B$.  Let $W_i^{(3)}$ be given by \eqref{Eq:Wmdef} in Subsection \ref{SSec:WLC}. Suppose that $w_i \in C^\infty(\bar B)$ satisfies \eqref{Eq:s2Yi} and \eqref{Eq:wiBl} for some $C_0 > 0$ and let $\tilde w_i$ and $\tilde g_i$ be defined by \eqref{Eq:twiDef} and \eqref{Eq:tgiDef}.  Then there exists a constant $C$ depending only on $n$, $(f,\Gamma)$, an upper bound for $\|g_i\|_{C^{9}(\bar B)}$ and $C_0$ such that the following estimate holds for all sufficiently large $i$:
\[
\tilde w_i(x) -  W_i^{(3)}(x)  \leq C\lambda_i^{-4} (\eta_{i,2} + \lambda_i^{-1})^2 (1 + |x|^7) + C \lambda_i^{-6} (1 + |x|^8) \text{ for }  |x| \leq \frac{1}{C} \lambda_i.
\]
Moreover, there exist $\hat r_i \rightarrow \infty$ and a positive non-decreasing function $\Psi: [0,\infty) \rightarrow (0,\infty)$ depending only on $n$ such that
\[
\tilde w_i(x) -   W_i^{(3)} (x)  \geq - C\lambda_i^{-4} (\eta_{i,2} + \lambda_i^{-1})^2 \Psi(|x|) \text{ for }  |x| \leq \hat r_i.
\]
\end{proposition}

\begin{proof} The proof is similar to that of Proposition \ref{Prop:RateXj} but uses Lemma \ref{Lem:WBarrier4} instead of Lemma \ref{Lem:WBarrier1}, and \eqref{Eq:s2W+1} instead of \eqref{Eq:s2W}. Let $C_2$ be given by Lemma \ref{Lem:WBarrier4} and define $
m_i^+ = \frac{1}{\lambda_i^{-4} (\eta_{i,2} + \lambda_i^{-1})^2} \sup_{|x| \leq C_2} (\tilde w_i(x) - W_i^{(3)}(x))$. One then uses Lemma \ref{Lem:WBarrier4} to show that
\[
\tilde w_i \leq W_i^{(3)} + \underline{\alpha}_i^+ \bar \phi_i \quad  \text{ in } A_i = \{C_2 \leq |x| \leq \frac{1}{C_3}\lambda_i\},
\]
where 
\begin{align*}
\bar \phi_i 	
	&= \lambda_i^{-4}((\eta_{i,2} + \lambda_i^{-1})^2 |x|^7 + 2 \lambda_i^{-2}  |x|^8 + 30 \lambda_i^{-2} |x|^6 -  \lambda_i^{-3} |x|^9 ),\\
\underline{\alpha}_i^+ 
	&= \max\{C_2, m_i^+ C_2^{-7}, 6C_3^{6}\}.
\end{align*}
The rest of the proof is essentially the same. We skip the details.
\end{proof}

\section{Compactness in dimensions $n \geq 6$}\label{Sec:Comp}

\begin{proof}[Proof of Theorem \ref{Thm:Comp}]

We split the proof into several cases.

\medskip
\noindent\underline{Case 1:} $n = 7$ or $n \geq 9$.

As explained in Section \ref{Sec:Outline}, we only need to show that if \eqref{Eq:hiSize} holds for $j = 2$ or $j = 3$, then $\eta_{i,j} \leq C\lambda_i^{-\nu}$ for $\nu \in (0,1]$ satisfying $j < \frac{n-2-2\nu}{2}$. Assume by contradiction, after passing to a subsequence, that
\begin{equation}
\eta_{i,j} \lambda_i^{\nu} \rightarrow \infty \text{ as } i \rightarrow \infty.
	\label{Eq:eijlarge}
\end{equation}

Let $W_i^{(j)}$ be defined by \eqref{Eq:Wmdef} and
\[
\psi_i^{(j)} = \tilde w_i - W_i^{(j)}.
\]
By Proposition \ref{Prop:RateXj}, we can select $\hat r_i \rightarrow \infty$ such that  
\[
- C \lambda_i^{-2j}\eta_{i,j}^2\Psi(|x|) \leq \psi_i^{(j)} \leq C \lambda_i^{-2j}\eta_{i,j}^2 (1 + |x|^{2j + 2 + 2\nu}) \text{ in } \{|x| \leq \hat r_i\}.
\]
Furthermore, by Liouville-type theorems (see \cite[Theorem 1.3]{LiLi05}), gradient estimates, Hessian estimates (see \cite{Chen05, GW03-IMRN}, \cite[Theorem 1.10]{Li09-CPAM}, \cite[Theorem 1.20]{LiLi03}, \cite{Wang06}) and the Evans--Krylov theorem, we can assume that estimates \eqref{Eq:o1Pert}, \eqref{Eq:Lw1p} and \eqref{Eq:Lw1} hold. By $W^{2,p}$ estimates (for elliptic equations in non-divergence form), we have after passing to a subsequence that $\frac{\psi_i^{(j)}}{\lambda_i^{-2j}\eta_{i,j}^2}$ converges in $C^{1,\alpha}_{\rm loc}(\RR^n)$ to a function $w_*^{(j)}$. Moreover, we can also assume that 
\begin{align*}
\frac{1}{\lambda_i^{-(j-\ell)}\eta_{i,j}} h_i^{(\ell)} 	
	&\rightarrow h_*^{(\ell)} \text{ for } 2 \leq \ell \leq j,\\
\hat h_*^{(j)} 
	&= \sum_{\ell=2}^j h_*^{(\ell)} \not\equiv 0.
\end{align*}
Note that, since $j \leq 3$ and in view of Remark \ref{Rem:div2h} and the assumption \eqref{Eq:eijlarge}, we have 
\[
\frac{1}{\eta_{i,j}}\lambda_i^{-j-1} W^2  \mathrm{DR}_\delta(\hat h_i^{(2j+1)}) \rightarrow 0,
\]
and so 
\[
\frac{1}{\eta_{i,j}} \hat z_i^{(j)} \rightarrow 0.
\] 
Therefore, by \eqref{Eq:Lw1}, we have
\[
L_* w_*^{(j)} =    W\Delta w_*^{(j)}
			- 2n x \cdot \nabla w_*^{(j)}  + 2n w_*^{(j)}
			=  f_*^{(j)} \text{ on } \RR^n,
\]
where
\begin{align*}
f_*^{(j)}  &=  - \frac{1}{2(n-1)} \widehat{\tilde R}_*^{(j)} - \frac{c_2}{2c_1} |\widehat{\tilde Z}_*^{(j)}|^2,\\
\widehat{\tilde R}_*^{(j)}
	&= W^2 (\pi_0 + \pi_1)\mathrm{QR}_\delta(\hat h_*^{(j)}),
	\\
\widehat{\tilde Z}_*^{(j)}
	&= W   x_d \partial_d \hat h_*^{(j)}
		+ W^2 \mathrm{DA}_\delta(\hat h_*^{(j)}).
\end{align*}
Recall that $c_1 > 0$ and $c_2 \leq 0$ (see Lemma \ref{Lem:c1c2}). 
In addition, $w_*^{(j)}$ is smooth and
\begin{equation}
\begin{cases}
w_*^{(j)}(0) = 0, \nabla w_*^{(j)}(0) = 0,\\
-C \Psi(|x|) \leq  w_*^{(j)}  \leq C(1 + |x|^{2j+2+2\nu}) .
\end{cases}
	\label{Eq:w*Prop}
\end{equation}

Note that the spherical averages $\bar w_*^{(j)}$ and $\bar f_*^{(j)}$ of $w_*^{(j)}$ and $f_*^{(j)}$ satisfy
\[
L_* \bar w_*^{(j)} = \bar f_*^{(j)} \text{ on } \RR^n.
\]
Observe that $\bar f_*^{(j)}$ is an even polynomial in $r$ and $\deg \bar f_*^{(j)} \leq 2j + 4$. We claim that $\deg \bar f_* < n$. Indeed, if $\deg \bar f_*^{(j)} = 2j + 4$, then $c_2 < 0$ and the leading coefficient of $\bar f_*$ is positive. In this case, since the upper bound for $w_*^{(j)}$ is $C(1 + |x|^{2j+2+2\nu}) \ll |x|^n$ for large $|x|$, we have by Lemma \ref{Lem:KerL-l0} that $2j + 4 < n$. If we have instead that $\deg \bar f_*^{(j)} < 2j + 4$, then since $\bar f_*^{(j)}$ is even, $\deg \bar f_*^{(j)} \leq 2j + 2< n$. 

By Lemma \ref{Lem:KerL-l0} once again and \eqref{Eq:w*Prop}, there exists a constant $c_* \leq 0$ such that
\[
\begin{cases}
\bar w_*^{(j)}(x) = c_*|x|^n + o(1) |x|^n,\\
\nabla \bar w_*^{(j)}(x) = n c_*|x|^{n-2} x + o(1) |x|^{n-1}
\end{cases} \text{ as } |x| \rightarrow \infty,
\]
Since $L_*(|x|^2 - 1) = 0$, we have by integrating by parts that
\begin{align}
\mathcal{I}^{(j)}
	&:= \int_{\RR^n} \bar f_*^{(j)} (x) (|x|^2 - 1) W^{-n-1}\,dx\nonumber\\
	&= \lim_{R \rightarrow \infty} \int_{B_R} \bar f_*^{(j)} (x) (|x|^2 - 1) W^{-n-1}\,dx\nonumber\\
	&= \lim_{R \rightarrow \infty} \int_{B_R} [L_* \bar w_*^{(j)}  (|x|^2 - 1) - L_*(|x|^2 - 1) \bar w_* ]  W^{-n-1}\,dx\nonumber\\
	&= \lim_{R \rightarrow \infty} \int_{\partial B_R} [\partial_r \bar w_*^{(j)} (|x|^2 - 1) - \bar w_*^{(j)} \partial_r (|x|^2 - 1)]W^{-n}\,dS\nonumber\\
	&= |\mathbb{S}^{n-1}| (n-2) c_* \leq 0.
	\label{Eq:FAI}
\end{align}

The rest of the proof is to show that \eqref{Eq:FAI} cannot hold, which will conclude the proof. We consider four subcases.

\medskip
\noindent\underline{Case 1a:} $j = 2$ and $n \geq 9$. 

In this case, a computation using Remarks \ref{Rem:div2h} and \ref{Rem:QRh} gives
\begin{equation}
f_*^{(2)} =  \frac{1}{2n(n-1)}  \|h_*^{(2)}\|^2 W^2 |x|^2 - \frac{2c_2}{c_1} W^2 |  h_*^{(2)}|^2.
	\label{Eq:f*2}
\end{equation}
Introducing
\[
I_{p,q} := \int_0^\infty (r^2-1) (r^2 + 1)^{-n-1+p} r^{n-1+q}\,dr \text{ for } -n <  q  < n - 2p, 
\]
we then find
\begin{align}
\mathcal{I}^{(2)}
 	&=  \frac{|\mathbb{S}^{n-1}|}{2n(n-1) } \|h_*^{(2)}\|^2 I_{2,2} 
 		 -  \frac{2c_2}{c_1} I_{2,4} \int_{\mathbb{S}^{n-1}}   |h_*^{(2)}|^2 \,dS.
		\label{Eq:Com1}
\end{align}
Note that\footnote{For non-negative integers $p,q$ (which will be all we need in this paper), this identity can be proved using induction.}
\[
I_{p,q} = \frac{p+q}{2}\frac{\Gamma(\frac{n+q}{2})\Gamma(\frac{n-q-2p}{2})}{ \Gamma(n+1-p)} \text{ for } -n <  q  < n - 2p.
\]
In particular, $I_{p,q} > 0$ when $p > 0$ and $0 < q < n - 2p$. Returning to \eqref{Eq:Com1} and recalling that $h_*^{(2)} \not\equiv0$ as well as $c_1 > 0$ and $c_2 \leq 0$ (see Lemma \ref{Lem:c1c2}), we see that $\mathcal{I}^{(2)} > 0$, which contradicts \eqref{Eq:FAI}.

\medskip
\noindent\underline{Case 1b:} $j = 2$ and $n = 7$.

In this case $n \leq 8 = 2j + 4$, and so we must have $c_2 = 0$. We may then repeat the computation in Case 1a to obtain
\begin{align*}
\mathcal{I}^{(2)}
 	=    \frac{|\mathbb{S}^{n-1}|}{2n(n-1) }\|h_*^{(2)}\|^2  I_{2,2}  > 0,
\end{align*}
which again contradicts \eqref{Eq:FAI}.

\medskip
\noindent\underline{Case 1c:} $j = 3$ and $n \geq 11$.

In this case, a computation using Remarks \ref{Rem:div2h} and \ref{Rem:QRh} gives
\begin{align}
f_*^{(3)}
	&=  \frac{1}{2n(n-1)}  \|h_*^{(2)}\|^2 W^2 |x|^2
		+ \frac{9}{4n(n-1)(n+2)}\|h_*^{(3)}\|^2 W^2 |x|^4\nonumber\\
		&\qquad 
	- \frac{c_2}{2c_1} \Big|W  (2 h_*^{(2)} + 3 h_*^{(3)})
		- \frac{3}{4(n-2)} W^2 \Delta h_*^{(3)}\Big|^2\nonumber\\
		&\qquad - \frac{1}{2(n-1)} W^2 \pi_1 \mathrm{QR}_\delta(\hat h_*^{(3)}).
	\label{Eq:f*3}
\end{align}
Note that the last term has zero spherical average. Therefore,
\begin{align*}
\mathcal{I}^{(3)}
	&= \int_{\RR^n} \Big\{\frac{1}{2n(n-1)}  \|h_*^{(2)}\|^2 W^2 |x|^2
		+ \frac{9}{4n(n-1)(n+2)}\|h_*^{(3)}\|^2 W^2 |x|^4\Big)\\
		&\qquad 
	- \frac{c_2}{2c_1} \Big(4W^2 |h_*^{(2)}|^2 + 9 W^2 | h_*^{(3)}|^2 + \frac{9}{16(n-2)^2} W^4 |\Delta h_*^{(3)}|^2\\
			&\qquad\qquad  - \frac{9}{2(n-2)} W^3 h_*^{(3)}:\Delta h_*^{(3)}\Big)\Big\} (|x|^2 - 1) W^{-n-1}\,dx\nonumber\\
	&= \mathcal{I}^{(2)} 
		+ \frac{9|\mathbb{S}^{n-1}|}{4n(n-1)(n+2)}\|h_*^{(3)}\|^2 I_{2,4}   \\
		&\qquad 
		- \frac{9c_2}{2c_1} I_{2,6} \int_{\mathbb{S}^{n-1}}|h_*^{(3)}|^2dS
		- \frac{9c_2}{32(n-2)^2c_1} I_{4,2} \int_{\mathbb{S}^{n-1}}|\Delta h_*^{(3)}|^2dS  \\
		&\qquad 
		+ \frac{9c_2}{4(n-2)c_1} I_{3,4} \int_{\mathbb{S}^{n-1}} h_*^{(3)}:\Delta h_*^{(3)} dS.
\end{align*}

We know that $\mathcal{I}^{(2)} \geq 0$ where equality holds if and only if $h_*^{(2)} \equiv 0$. For the other terms, we make a few observations.
\begin{itemize}

\item Writing $(h_*^{(3)})_{ab} = T_{abcde} x_c x_d x_e$ with $T$ symmetric in $(c,d,e)$ and $\Delta (h_*^{(3)})_{ab} = 6U_{abc} x_c$ (that is, $U_{abc} = T_{abcdd}$), we get
\begin{align*}
\int_{\mathbb{S}^{n-1}} |h_*^{(3)}|^2\,dS 
	&= \frac{3|\mathbb{S}^{n-1}|}{n(n+2)(n+4)} (2|T|^2 + 3|U|^2),\\
\int_{\mathbb{S}^{n-1}} |\Delta h_*^{(3)}|^2\,dS 
	&= \frac{36|\mathbb{S}^{n-1}|}{n} |U|^2,\\
\int_{\mathbb{S}^{n-1}} h_*^{(3)}:\Delta h_*^{(3)}\,dS 
	&= \frac{18|\mathbb{S}^{n-1}|}{n(n+2)} |U|^2.
\end{align*}
\item We also have
\begin{align*}
\sum_c U_{abc}^2 
	&= \sum_{c,d} T_{abcdd} U_{abc} = \frac{1}{3} \sum_{c,d,e} T_{abcde} (U_{abc} \delta_{de} + U_{abd} \delta_{ce} + U_{abe} \delta_{cd})\\
	&\leq \frac{1}{3} \Big(\sum_{c,d,e} T_{abcde}^2\Big)^{1/2} \Big[\sum_{c,d,e}(U_{abc} \delta_{de} + U_{abd} \delta_{ce} + U_{abe} \delta_{cd})^2\Big]^{1/2}\\
	&\leq \frac{(n+2)^{1/2}}{3^{1/2}} \Big(\sum_{c,d,e} T_{abcde}^2\Big)^{1/2} \Big[\sum_{c}U_{abc}^2\Big]^{1/2}.
\end{align*}
This implies $|U|^2 \leq \frac{n+2}{3} |T|^2$.
\end{itemize}

Therefore,
\begin{align*}
&I_{2,6} \int_{\mathbb{S}^{n-1}}|h_*^{(3)}|^2dS
		 + \frac{1}{16(n-2)^2} I_{4,2} \int_{\mathbb{S}^{n-1}}|\Delta h_*^{(3)}|^2dS \\
	&\qquad 
		 - \frac{1}{2(n-2)} I_{3,4} \int_{\mathbb{S}^{n-1}} h_*^{(3)}:\Delta h_*^{(3)} dS\\
		 &\qquad\qquad = \frac{3|\mathbb{S}^{n-1}|}{4n(n-2)(n+2)(n+4)} I_{2,6} (8(n-2)|T|^2 - 9|U|^2) \geq 0,
\end{align*}
where equality holds if and only if $h_*^{(3)} \equiv 0$. As $h_*^{(2)}$ and $h_*^{(3)}$ cannot be simultaneously zero, we deduce that $\mathcal{I}^{(3)} > 0$, which is a contradiction.

\medskip
\noindent\underline{Case 1d:} $j = 3$ and $9 \leq n \leq 10$.

In this case $n \leq 10 = 2j + 4$, and so we must have $c_2 = 0$ or $h_*^{(3)} - \frac{|x|^2}{4(n-2)} \Delta h_*^{(3)} \equiv 0$. If the latter holds, then by applying the Laplacian to this identity, one has $\Delta h_*^{(3)} \equiv 0$, which implies $h_*^{(3)} = (h_*^{(3)} - \frac{|x|^2}{4(n-2)} \Delta h_*^{(3)}) + \frac{|x|^2}{4(n-2)} \Delta h_*^{(3)} \equiv 0$.

Now if $h_*^{(3)} \equiv 0$, then $h_*^{(2)} \neq 0$ and so $\mathcal{I}^{(3)} = \mathcal{I}^{(2)} > 0$. If $h_*^{(3)} \not\equiv 0$, then $c_2 = 0$ and
\begin{align*}
\mathcal{I}^{(3)}
	&= \mathcal{I}^{(2)} 
		+ \frac{9|\mathbb{S}^{n-1}|}{4n(n-1)(n+2)}\|h_*^{(3)}\|^2 I_{2,4},
\end{align*}
which is again positive. In either case, we have a contradiction.

\medskip
\noindent\underline{Case 2:} $n = 6$.

In this case we have $\eta_{i,2} \leq C$ and we need to show $\eta_{i,2} \rightarrow 0$.  Assume by contradiction, after passing to a subsequence, that $\|h_i^{(2)}\| \geq \frac{1}{C} > 0$. By Proposition \ref{Prop:RateXj2}, we can select $\hat r_i \rightarrow \infty$ such that  
\[
- C \lambda_i^{-4}\Psi(|x|) \leq \psi_i^{(2)} \leq C \lambda_i^{-4} (1 + |x|^{6}) \text{ in } \{|x| \leq \hat r_i\}.
\]
As before, we have after passing to a subsequence that $\lambda_i^{4}\psi_i^{(2)}$ converges in $C^{1,\alpha}_{\rm loc}(\RR^n)$ to a function $w_*^{(2)}$, $h_i^{(2)} \rightarrow h_*^{(2)} \not\equiv 0$, 
\[
\begin{cases}
L_* w_*^{(2)} =  f_*^{(2)} \text{ on } \RR^n,\\
w_*^{(2)}(0) = 0, \nabla w_*^{(2)}(0) = 0,\\
-C \Psi(|x|) \leq  w_*^{(2)}  \leq C(1 + |x|^{6}) ,
\end{cases}		
\]
where $f_*^{(2)}$ is given by \eqref{Eq:f*2}. As before, by considering the spherical averages $\bar w_*^{(2)}$ and $\bar f_*^{(2)}$ and using Lemma \ref{Lem:KerL-l0}, we see that $\deg \bar f_*^{(2)} < n$, which is impossible since $h_*^{(2)} \not\equiv 0$. This concludes the proof when $n = 6$.

\medskip
\noindent\underline{Case 3:} $n = 8$.

In this case we have $\eta_{i,2} \leq C$ and we need to show $\eta_{i,2} \lambda_i$ is bounded and $\|h_i^{(3)}\| \rightarrow 0$.

We first show that $\eta_{i,2} \lambda_i$ is bounded. (Note that the argument in Case 1 applies yielding $\eta_{i,2} \lambda_i^\nu$ is bounded for any $\nu \in (0,1)$, but this is insufficient for our purposes.) Suppose by contradiction that
\begin{equation}
\eta_{i,2} \lambda_i \rightarrow \infty \text{ as } i \rightarrow \infty.
	\label{Eq:eij2n8large}
\end{equation}

Let $\psi_i^{(3)} = \tilde w_i - W_i^{(3)}$ as before. By Proposition \ref{Prop:RateXj2n8}, we can select $\hat r_i \rightarrow \infty$ such that  
\[
- C \lambda_i^{-4}\eta_{i,2}^2\Psi(|x|) \leq \psi_i^{(3)} \leq C \lambda_i^{-4}(\eta_{i,2} + \lambda^{-1})^2 (1 + |x|^7) + C\lambda_i^{-6} (1 + |x|^8) \text{ in } \{|x| \leq \hat r_i\}.
\]
As in Case 1, we have after passing to a subsequence that $\frac{\psi_i^{(3)}}{\lambda_i^{-4}\eta_{i,2}^2}$ converges in $C^{1,\alpha}_{\rm loc}(\RR^n)$ to a function $w_*^{(3)}$, $\frac{1}{\eta_{i,2}} h_i^{(2)} \rightarrow h_*^{(2)} \not\equiv 0$, $\frac{1}{\lambda_i \eta_{i,2}} h_i^{(3)} \rightarrow 0$ (thanks to \eqref{Eq:eij2n8large}),
\[
\begin{cases}
L_* w_*^{(3)} = f_*^{(2)} \text{ on } \RR^n,\\
w_*^{(3)}(0) = 0, \nabla w_*^{(3)}(0) = 0,\\
-C \Psi(|x|) \leq  w_*^{(3)}  \leq C(1 + |x|^7),
\end{cases}
\]
with $f_*^{(2)}$ given by \eqref{Eq:f*2}. Moreover, using Lemma \ref{Lem:KerL-l0}, we also have that $L_* \bar w_*^{(3)} = \bar f_*^{(2)}$ and $\deg \bar f_*^{(2)} < 8$, which implies $c_2 = 0$. As in Case 1b, this amounts to a contradiction. We thus have that $\eta_{i,2} \lambda_i$ is bounded.

As $\eta_{i,2} \lambda_i$ is bounded, the bound for $\psi_i^{(3)}$ becomes
\[
- C \lambda_i^{-6} \Psi(|x|) \leq \psi_i^{(3)} \leq C\lambda_i^{-6} (1 + |x|^8) \text{ in } \{|x| \leq \hat r_i\}.
\]
Now, after passing to a subsequence, we have that $\lambda_i^6 \psi_i^{(3)}$ converges in $C^{1,\alpha}_{\rm loc}(\RR^n)$ to a function $w_*^{(3)}$, $\lambda_i h_i^{(2)} \rightarrow h_*^{(2)}$, $h_i^{(3)} \rightarrow h_*^{(3)}$,
\[
\begin{cases}
L_* w_*^{(3)} = f_*^{(3)} \text{ on } \RR^n,\\
w_*^{(3)}(0) = 0, \nabla w_*^{(3)}(0) = 0,\\
-C \Psi(|x|) \leq  w_*^{(3)}  \leq C(1 + |x|^8),
\end{cases}
\]
with $f_*^{(3)}$ given by \eqref{Eq:f*3}. Moreover, as before, we also have that $L_* \bar w_*^{(3)} = \bar f_*^{(3)}$ and $\deg \bar f_*^{(3)} < 8$. In particular, the degree-eight and degree-ten parts of $\bar f_*^{(3)}$ arising from averaging \eqref{Eq:f*3} must be absent. Considering the degree-ten part, we have $c_2 = 0$ or $h_*^{(3)} \equiv 0$ as in Case 1d. Furthermore, if $c_2 = 0$, then the consideration of the degree-eight part leads to $h_*^{(3)} \equiv 0$. We thus have $\|h_i^{(3)}\| \rightarrow 0$ as desired.
\end{proof}

\appendix
\section{On the Weyl curvature tensor of ellipsoids}\label{App:Ellipsoids}

In this appendix, we show that an $n$-dimensional ellipsoid in $\RR^{n+1}$ with pairwise distinct axis lengths has nowhere vanishing Weyl tensor.

\begin{lemma}\label{Lem:Ellipsoid}
Let $n \geq 4$ and assume that $a_1, \ldots, a_{n+1}$ are distinct positive numbers. Then the Weyl tensor of the ellipsoid $E := \big\{x \in \RR^{n+1}: \sum_{i=1}^{n+1} \frac{x^2}{a_i^2} = 1\big\}$ vanishes nowhere on $E$.
\end{lemma}

 We start by recalling the following simple consequence of the Gauss equation on the vanishing of the Weyl tensor of an embedded hypersurface in Euclidean space.
 
\begin{lemma}\label{Lem:WSU}
Let $n \geq 4$ and $M^n$ be a smooth embedded hypersurface in $\RR^{n+1}$. Then the Weyl tensor of $M$ vanishes at a point $p_0 \in M$ if and only if $M$ is quasi-umbilic at $p_0$, that is, at least $n-1$ principal curvatures of $M$ at $p_0$ are equal.
\end{lemma}

\begin{proof}
Let $\kappa_1 \leq \cdots \leq \kappa_n$ denote the principal curvatures of $M$. Consider an orthonormal frame near $p_0 \in M$ in which the second fundamental form of $M$ is given by $H_{ij} = \kappa_i \delta_{ij}$. In this frame, by the Gauss equation, the Riemann curvature tensor, the Schouten tensor and the Weyl tensor of $M$ are given by
\begin{align*}
\mathrm{Riem}_{ijk\ell} 
	&= \kappa_i \kappa_j (\delta_{ik} \delta_{j\ell} - \delta_{i\ell}\delta_{jk}),\\
A_{ik}
	&= \frac{1}{n-2} \delta_{ik} \Big( \kappa_i \sum_{t} \kappa_t - \kappa_i^2 - \frac{1}{n-1} \sum_{t < s} \kappa_t \kappa_s\Big),\\
\mathrm{Weyl}_{ijk\ell}
	&= \mathrm{Riem}_{ijk\ell} - A_{ik}\delta_{j\ell} - A_{j\ell} \delta_{ik} + A_{i\ell} \delta_{jk} + A_{jk} \delta_{i\ell}\\
	&= \Big[\kappa_i \kappa_j - \frac{1}{n-2} (\kappa_i + \kappa_j)\sum_{t } \kappa_t  + \frac{1}{n-2}(\kappa_i^2 + \kappa_j^2)\\
		&\qquad + \frac{2}{(n-1)(n-2)} \sum_{t < s} \kappa_t \kappa_s \Big](\delta_{ik} \delta_{j\ell} - \delta_{i\ell}\delta_{jk}).
\end{align*}
It follows that the Weyl curvature vanishes at $p_0$ if and only if the principal curvatures of $M$ at $p_0$ satisfy\footnote{Note that \eqref{Eq:ZWCrit} always holds when $n = 3$.}
\begin{multline}
\kappa_i \kappa_j - \frac{1}{n-2} (\kappa_i + \kappa_j)\sum_{t } \kappa_t  + \frac{1}{n-2}(\kappa_i^2 + \kappa_j^2)\\
	+ \frac{2}{(n-1)(n-2)} \sum_{t < s} \kappa_t \kappa_s = 0 \text{ for all } i \neq j.
	\label{Eq:ZWCrit}
\end{multline}

It is straightforward to check that if $M$ is quasi-umbilic at $p_0$, then \eqref{Eq:ZWCrit} holds. Conversely, suppose that \eqref{Eq:ZWCrit} holds. Comparing  \eqref{Eq:ZWCrit} for the pairs $(i,j)$ and $(i,\ell)$, we deduce that
\begin{equation}
(\kappa_j - \kappa_\ell) \Big[\kappa_i - \frac{1}{n-2} \sum_{t } \kappa_t  + \frac{1}{n-2}( \kappa_j + \kappa_\ell)\Big] = 0 \text{ for all } i \neq j \neq \ell \neq i.
	\label{Eq:ZWC-2}
\end{equation}
If all the principal curvatures of $M$ at $p_0$ are equal, there is nothing to prove. Thus, we may assume that there is a pair of unequal principal curvatures $\kappa_j \neq \kappa_\ell$ at $p_0$, say with $j < \ell$. By \eqref{Eq:ZWC-2}, this implies that all other principal curvatures are equal to
\[
\frac{1}{n-2} \sum_{t } \kappa_t  - \frac{1}{n-2}( \kappa_j + \kappa_\ell).
\]
By the ordering of the $\kappa_i$'s, we may assume $(j,\ell) = (1,2)$ or $(j,\ell) = (n-1,n)$. Since $n \geq 4$, this further implies that $\kappa_2 = \ldots = \kappa_{n-1}$ and these are also equal to either $\kappa_1$ or $\kappa_n$. Thus at least $n-1$ principal curvatures of $M$ at $p_0$ are equal.
\end{proof}

We can now prove the fact that $E$ has nowhere vanishing Weyl tensor.

\begin{proof}[Proof of Lemma \ref{Lem:Ellipsoid}]
By Lemma \ref{Lem:WSU}, it suffices to show that $E$ is nowhere quasi-umbilic. Without loss of generality, we assume $a_1 >  \cdots > a_{n+1}$. Consider an arbitrary point $p_0 \in E$ where we will show that $E$ is not quasi-umbilic. Let $F(x) = \sum_{i=1}^{n+1} \frac{x_i^2}{a_i^2} - 1$ so that $E$ is the zero level set of $F$. By a simple rescaling, we may assume without loss of generality that $|\nabla F(p_0)| = 1$. Then there exists an $(n+1)\times (n+1)$ orthogonal matrix $O$ such that the top-left $n \times n$ submatrix of $O^T \nabla^2 F(p_0) O$ is a diagonal matrix with diagonal entries equal to the principal curvatures $\kappa_1, \ldots, \kappa_n$ of $E$ at $p_0$, arranged in ascending order. By Cauchy's interlacing theorem, the $\kappa_i$'s and the eigenvalues of $\nabla^2 F(p_0)$ satisfy the relation
\[
\frac{2}{a_1^2} \leq \kappa_1 \leq \frac{2}{a_2^2} \leq \kappa_2 \leq \ldots \leq \frac{2}{a_{n}^2} \leq \kappa_n \leq \frac{2}{a_{n+1}^2}.
\]
Since the $a_i$'s are distinct, this implies that the multiplicity of each principal curvature is at most two. As $n \geq 4$, this implies that $E$ is not quasi-umbilic at $p_0$.
\end{proof}

\section{Some analysis of the linearized equation}

Let $L_*$ denote the linearized operator at $W$, i.e.
\begin{align*}
L_* z 
	=  W \Delta z - 2n x \cdot \nabla z +  2n z
	= W^{n+1} \Big[\nabla \cdot \big( W^{-n} \nabla z \big) + 2n W^{-n-1}z\Big].
\end{align*}

\subsection{An inhomogeneous B\^ocher-type result}

We give a B\^ocher-type result for the operator $L_*$.

\begin{lemma}\label{Lem:LBocher}
Let $n \geq 3$ and $R > 0$. Assume that $w$ is a smooth function satisfying for some $C > 0$ and $\gamma < n$
\begin{align*}
&|L_* w| \leq C|x|^\gamma \text{ in } \{|x| > R\},\\
& w(x)  \leq  C|x| ^n \text{ in } \{|x| > R\}.
\end{align*}
Then there exists a constant $c$ such that
\[
\begin{cases}
w(x) = c|x|^n + o(|x|^n),\\
\nabla w(x) = nc|x|^{n-2}x + o(|x|^{n-1})
\end{cases}
	\text{ as } |x| \rightarrow \infty.
\]
\end{lemma}

\begin{proof} 
Without loss of generality, we may assume $R > 1$. Let $\hat w$ denote the Kelvin transformation of $w$: $\hat w(x) = |x|^2 w(x/|x|^2)$ for $|x| < 1/R$. By the conformal invariant property of $L_*$, we have
\begin{align*}
&|L_* \hat w| \leq C|x|^{-\gamma}  \text{ in } \{0 < |x| < 1/R\},\\
&\hat w(x)  \leq  C|x| ^{2-n} \text{ in } \{0 < |x| < 1/R\}.
\end{align*}
We need to show that there exists a constant $c$ such that
\begin{equation}
\begin{cases}
\hat w(x) = c|x|^{2-n} + o(1) |x|^{2-n},\\
\nabla \hat w(x) = -(n-2)c|x|^{-n} x + o(1) |x|^{1-n}
\end{cases}\text{ as } |x| \rightarrow 0.
	\label{Eq:hatwAsymp}
\end{equation}

Note that $L_*(1 - |x|^2) = 0$ and $1 - |x|^2 > 0$ in $\{|x| < 1/R\}$. Standard elliptic theories imply that there exists a unique $v \in W_0^{1,\frac{n}{n-1}}(\{|x| < 1/(2R)\})$ such that $L_* v = L_*\hat w$ in $\{|x| < 1/(2R)\}$ and moreover $
|v(x)| + |x| |\nabla v(x)| \leq o(|x|^{2-n})$ as $|x| \rightarrow 0$. Therefore, by replacing $\hat w$ by $\hat w - v$, we may assume that $L_* \hat w = 0$ in $\{0 < |x| < 1/(2R)\}$. Furthermore, by replacing $\hat w$ by $\hat w - a G$ for a sufficiently large $a$ where $G$ is the Green function of $L_*$ in $\{|x| < 1/R\}$ with pole at the origin, we may also assume that $\hat w < 0$ in $\{0 < |x| < 1/(2R)\}$. Standard results on isolated singularities of positive solutions of linear elliptic equations (see, e.g., \cite{Bocher1903,GilbargSerrin56}) give \eqref{Eq:hatwAsymp}.
\end{proof}

\subsection{Analysis in rotational symmetry}

When $w$ is rotationally symmetric, we have
\begin{align*}
L_* w
	&=  (1 + r^2) w''(r) 
		+ \frac{1}{ r}[ (n - 1) - (n+1) r^2] w'(r) 
		+ 2n w(r)  .
\end{align*}

\begin{lemma}\label{Lem:KerL-l0}
Let $n \geq 3$. Under rotational symmetry, a basis for the kernel of $L_*$ is given by
\begin{align*}
A_{0}^{+}(r)
	&= r^2 - 1,\\
A_{0}^{-}(r)
	&=-  \frac{(r^2 + 1)^n}{r^{n } } + n  (r^2 - 1) \int_{1}^r   \frac{ (s^2 + 1)^{n-1}}{s^{n+1}} ds,
\end{align*}
where 
\begin{align*}
A_0^-(r) &= \frac{2}{n-2} r^{2-n} + O(r^{3-n}) \text{ as } r \rightarrow 0,\\
A_0^-(r) &= \frac{2}{n-2} r^{n} + O(r^{n-1}) \text{ as } r \rightarrow \infty.
\end{align*}
Moreover, for any given continuous function $g: (0,\infty) \rightarrow \RR$, the general solution to $L_* w = g$ in $(0,\infty)$
is given by
\begin{align*}
w(r) 
	&= c_1 A_0^+(r) + c_2 A_0^-(r) 
		+ (r^2 - 1) \int_{1}^r \frac{(\rho^2 + 1)^n}{\rho^{n-1} (\rho^2 - 1)^{2} } \int_{1}^{\rho} \frac{ s^{n-1} (s^2 - 1)}{(s^2 + 1)^{n+1}}  g(s)ds\,d\rho.
\end{align*}
\end{lemma}

\begin{proof}
The proof is standard and omitted.
\end{proof} 

In particular, if $g(r) = a r^{m} + O(r^{m-1})$ as $r \rightarrow \infty$ for some $a, m \in \RR$, then the solution $w$ satisfies
\[
w(r) = \begin{cases}
	\frac{a}{(m-n)(m-2)} r^m + o(r^{m}) &\text{ if } m > n,\\
	\frac{a}{n-2} r^n \ln r + O(r^n) & \text{ if } m = n,\\
	cr^n + o(r^n) & \text{ if } m < n
	\end{cases} \text{ as } r \rightarrow \infty,
\]
where in the third branch, $c$ is an undetermined constant.

\subsection{Invertibility of $L_*$ on spaces of polynomials}

Recall the operators $\pi_0$ and $\pi_1$ defined by \eqref{Eq:pi0} and \eqref{Eq:pi1}. 
For $d \geq 2$, let $\mathcal{P}_+^d$ denote the space of polynomials $q$ of degree at most $d$ on $\RR^n$ such that $\pi_0q = \pi_1q = 0$, i.e.
\[
\int_{\SSphere^{n-1}} q(r\theta)\,dS(\theta) = \int_{\SSphere^{n-1}} q(r\theta)\theta_a\,dS(\theta) = 0 \text{ for all } r > 0, 1 \leq a \leq n.
\]

\begin{proposition}\label{Prop:LBVP}
Let $d \geq 2$ be an integer. If $n$ is even, suppose also that $d < n + 2$. Then, for every $q \in \mathcal{P}_+^d$, there exists a unique $z \in \mathcal{P}_+^d$ satisfying 
\[
L_* z= q \text{ on }\RR^n.
\]
\end{proposition}

We will use the spherical harmonic decomposition. If we use polar coordinates $x = r\theta$ with $r = |x|$ and $\theta = x/|x|$ and consider the separation of variables ansatz $z(x) = A(r) h(\theta)$ for a spherical harmonic $h$ of degree $\ell$, then $L_* z = L_{\ell}A(r) h(\theta)$ with
\begin{align*}
L_{\ell}A(r) 
	&=  (1 + r^2) A''(r) 
		+ \frac{1}{ r}[ (n - 1) - (n+1) r^2] A'(r) \\
		&\qquad 
		- \frac{1}{r^2} [\ell(\ell + n-2) + (\ell-2)(\ell + n)r^2] A(r)  .
\end{align*}

In the sequel, let $p^{\bar j}$ denote the rising factorial, $p^{\bar j} = p(p+1) \cdots (p + j - 1)$. For $m_1, m_2 \in \ZZ$ with $m_2 - m_1$ even and non-negative, let
\[
P_{m_1}^{m_2} = \Big\{f: (0,\infty) \rightarrow \RR\Big| f(r) = \sum_{m_1 \leq m_1 + 2j \leq m_2}  c_j r^{m_1  + 2j}, c_j \in \RR\Big\}.
\]

\begin{lemma}\label{Lem:KerL}
Let $\ell \geq 2$.
\begin{enumerate}[(i)]
\item If $n$ is even, then a basis for the kernel of $L_{\ell}$ is given by
\begin{align}
A_{\ell}^{+}(r)
	&= \sum_{j=0}^{n/2} (-1)^j \frac{(\ell - 1)^{\bar j} (-n/2)^{\bar j}}{j! (n/2 + \ell)^{\bar j} } r^{\ell + 2j},\label{Eq:A+defP}\\
A_{\ell}^{-}(r)
	&= \sum_{j=0}^{n/2} (-1)^j \frac{(\ell - 1)^{\bar j} (-n/2)^{\bar j}}{j! (n/2 + \ell)^{\bar j} } r^{ -\ell + 2 - 2j}.\nonumber
\end{align}
\item If $n$ is odd, then a basis for the kernel of $L_\ell$ is given by
\begin{align}
A_{\ell}^+(r) 
	&= \sum_{j=0}^{\infty} (-1)^j  \frac{(\ell - 1)^{\bar j} (-n/2)^{\bar j}}{j! (n/2 + \ell)^{\bar j} } r^{\ell + 2j},
	\label{Eq:A+def}\\
A_{\ell}^{*}(r)
	&= \sum_{j=0}^{n+\ell-1} (-1)^j  \frac{(-n-\ell+1)^{\bar j} (-n/2)^{\bar j} }{j! (-n/2 - \ell + 2)^{\bar j}} r^{-n-\ell + 2 + 2j}.
	\label{Eq:A*def}
\end{align}
(Here $A_{\ell}^+(r)$ is defined for $r < 1$ by \eqref{Eq:A+def}, and elsewhere by analytic continuation.) 
Moreover, the only Laurent polynomials in the kernel of $L_{\ell}$ are multiples of $A_\ell^*$.
\end{enumerate}
\end{lemma}

We note that, when $n$ is even, the series in \eqref{Eq:A+def} terminates after finitely many terms and reduces to the finite sum in \eqref{Eq:A+defP}.

\begin{proof} Note that $r = 0$ is a regular singular point for $L_{\ell}$ with indices $\alpha_+ = \ell$ and $\alpha_- = - n - \ell + 2$. We thus look for series solutions to $L_{\ell}A = 0$ in the form
\begin{align}
A_{\ell}^+(r) &= \sum_{j=0}^\infty c_j r^{\ell + 2j}, \qquad c_0 \neq 0,\label{Eq:LS1}\\
A_{\ell}^-(r) &= \sum_{j=0}^\infty d_j r^{-n-\ell + 2 + 2j}, \qquad d_0 \neq 0.\label{Eq:LS2}
\end{align}

Consider the case that $n$ is even. Inserting \eqref{Eq:LS1} and \eqref{Eq:LS2} into $L_{\ell} A = 0$ leads to
\begin{align*}
(j + 1)(n/2 + \ell + j) c_{j+1}
	&=  ( \ell - 1 + j)(n/2 - j) c_j, \quad j \geq 0,\\
(j+1) (-n/2 - \ell + 2 + j)d_{j+1}
	&= (n/2 - j)(-n - \ell + 1 + j) d_j, \quad j \geq 0.
\end{align*}
From the first equation, we deduce that $c_j = 0$ for $j > n/2$ and 
\[
c_j 
	=  (-1)^j  \frac{(\ell - 1)^{\bar j} (-n/2)^{\bar j}}{j! (n/2 + \ell)^{\bar j} }c_0 , \qquad   0 \leq j \leq n/2.
\]
\[
(n/2 - j+1) (   \ell - 2 + j)d_{n/2-j+1}
	 =  j ( n/2 + \ell - 1 + j) d_{n/2 -j}, \quad j \geq 0.
\]
From the second equation, we may choose $d_j = 0$ for $j > n/2$ and
\[
d_{n/2-j}
	= (-1)^j \frac{( \ell-1)^{\bar j} (-n/2)^{\bar j} }{j! ( n/2 + \ell)^{\bar j}}		d_{n/2} , \qquad  0 \leq j \leq n/2.
\]
It follows that $A_{\ell}^\pm$ form a basis of the kernel of $L_{\ell}$.

Consider now the case where $n$ is odd. A similar computation shows that \eqref{Eq:LS1} leads to the infinite series $A_\ell^+$ in \eqref{Eq:A+def} (which converges absolutely for $r < 1$), and \eqref{Eq:LS2} leads to the Laurent polynomial $A_{\ell}^{*}$ in \eqref{Eq:A*def}. We omit the details.
\end{proof}

\begin{corollary}\label{Cor:ImL}
Let $\ell \geq 2$ and $J \geq 0$. If $n$ is even, assume also that $J < n/2$. Then, for every polynomial $g \in P_{\ell}^{\ell + 2J}$ there exists a unique polynomial $f \in P_{\ell}^{\ell + 2J}$ such that $L_{\ell}f = g$.
\end{corollary}

\begin{proof}
Let $X = P_{\ell}^{\ell + 2J}$. Observe that $L_{\ell}(X) \subset X$ (since $L_\ell(r^\ell) = -2n(\ell-1)r^\ell$). By Lemma \ref{Lem:KerL}, $L_{\ell}$ is injective on $X$. Since $\dim X = J + 1 < \infty$, we have that $L_{\ell}$ is a bijection from $X$ onto $X$. The conclusion follows.
\end{proof}

\begin{proof}[Proof of Proposition \ref{Prop:LBVP}]
Note that every $q \in \mathcal{P}_+^d$ can be decomposed uniquely as
\[
q(x) = \sum_{\ell=2}^{d} \sum_{k=0}^{[\frac{d - \ell}{2}]} r^{\ell + 2k} h_{\ell,k}(\theta)
\]
where each $h_{\ell,k}$ is a spherical harmonic of degree $\ell$. The conclusion then follows from Corollary \ref{Cor:ImL}.
\end{proof}

\section*{Acknowledgments.} Li is partially supported by NSF Grant DMS-2247410
and DMS-2554267. 

\section*{AI statement.} 

A first draft of the paper, in which a compactness result for the $\sigma_2$-Yamabe problem was proved under the stronger assumption that $|\mathrm{Weyl}_g| > 0$ and $n \geq 9$,  was completed without any AI involvement in October 2025. This result was announced at the conference \textit{When Analysis Meets Geometry}, honoring Sun-Yung Alice Chang and Paul Yang and their many contributions (Santa Cruz, California, USA, May 17--21, 2026) and at the \textit{International Conference in Memory of Haim Brezis} (Paris, France, June 22--25, 2026). In September 2026, we used OpenAI's ChatGPT (Edu 5.6, Edu 6 and Pro 6) to assist us with the exposition, which led to a simplification of our original argument. We subsequently extended our result to the general fully nonlinear Yamabe problem.

\section*{Rights retention statement.} 

For the purpose of Open Access, the authors have applied a CC BY public copyright licence to any Author Accepted Manuscript (AAM) version arising from this submission.

\newcommand{\noopsort}[1]{}

\end{document}